\documentclass[12pt,a4paper]{article}

\usepackage{graphicx}
\usepackage{subfig}
\usepackage{amsmath,amsthm,amssymb}
\usepackage{esint}
\usepackage{mathrsfs}
\usepackage{appendix}
\usepackage{enumitem}

\usepackage{hyperref}

\usepackage[left=2.2cm,right=2.2cm,top=3cm,bottom=3.5cm]{geometry}

\usepackage{color}
\usepackage{array}
\usepackage{url}

\usepackage{float}

\newtheorem{theorem}{Theorem}[section]
\newtheorem*{theorem*}{Theorem}
\newtheorem{lemma}[theorem]{Lemma}
\newtheorem{corollary}[theorem]{Corollary}

\theoremstyle{definition}
\newtheorem{definition}[theorem]{Definition}

\theoremstyle{remark}
\newtheorem{remark}[theorem]{Remark}
\usepackage{authblk}

\usepackage{mathtools}
\usepackage{amssymb}
\usepackage{appendix}
\usepackage{multirow}

\numberwithin{equation}{section}

\usepackage[numbers,sort&compress]{natbib}

\DeclareMathOperator{\Span}{span}
\DeclareMathOperator*{\Lim}{Lim}

\allowdisplaybreaks

\title{Anomalous dissipation in a boundary-driven incompressible fluid}

\author[]{Claude Bardos\footnote{Laboratoire J.-L. Lions, BP187, 75252 Paris Cedex 05, France; Wolfgang Pauli Institute - Inst. CNRS Pauli, Faculty of Mathematics, University of Vienna, A-1090 Wien, Austria.} \,, Daniel W. Boutros\footnote{School of Mathematics, Institute for Advanced Study, Princeton NJ 08540, USA. Email: \textsf{dwb@ias.edu}} \space and Edriss S. Titi\footnote{Department of Applied Mathematics and Theoretical Physics, University of Cambridge, Cambridge CB3 0WA UK; Department of Mathematics, Texas A\&M University, College Station, TX 77843-3368, USA; also Department of Computer Science and Applied Mathematics, Weizmann Institute of Science, Rehovot 76100, Israel. Emails: \textsf{Edriss.Titi@maths.cam.ac.uk} \; \textsf{titi@math.tamu.edu}}}

\date{December 12, 2026}

\begin{document}

\maketitle

\begin{abstract}
We consider the two-dimensional anisotropic hydrostatic Navier-Stokes equations in the half-space, or in other words the primitive equations of oceanic dynamics with only horizontal viscosity. We prove that for every non-constant initial data on the boundary anomalous dissipation of either the energy or the enstrophy occurs. This provides a very large class of examples of anomalous dissipation for a nonlinear incompressible fluid model. As is very common in the theory of hydrodynamic turbulence, the mechanism driving the dissipation anomaly is the instability caused by boundary effects. Note that commonly in large-scale oceanic dynamics the horizontal viscosity is much larger than the vertical viscosity which justifies neglecting the vertical viscosity term. The results of this paper could therefore be interpreted as a first rigorous example of the onset and development of turbulence in large-scale oceanic dynamics.
\end{abstract}


\vspace{0.1cm} \noindent \textbf{Mathematics Subject Classification:} 	35Q35 (primary), 35A01,	35A21, 35B44, 35D35, 35Q30, 76D03, 76D10, 76F99, 86A05 (secondary)

\section{Introduction}
In this paper, we will consider the following system of a two-dimensional hydrostatic incompressible fluid
\begin{align}
&\partial_t u + u \partial_x u + v \partial_y u - \mu \partial_{xx} u + \partial_x P = 0, \label{hydrostaticnavierstokes1} \\
&\partial_y P = 0, \quad \partial_x u + \partial_y v = 0, \label{hydrostaticnavierstokes2}
\end{align}
where the spatial domain is $\Omega \coloneqq \mathbb{T} \times \mathbb{R}_+$, $u : \Omega \times [0,T] \rightarrow \mathbb{R}$ is the horizontal velocity, $v : \Omega \times [0,T] \rightarrow \mathbb{R}$ is the vertical velocity, $\mu > 0$ is the (horizontal) viscosity and $P : \Omega \times [0,T] \rightarrow \mathbb{R}$ is the pressure (which is a given function of $x$ and $t$ due to the hydrostatic balance). We will call system \eqref{hydrostaticnavierstokes1}-\eqref{hydrostaticnavierstokes2} the anisotropic-viscous hydrostatic Navier-Stokes equations, or the hydrostatic Navier-Stokes equations (for the sake of brevity). Note that equations \eqref{hydrostaticnavierstokes1}-\eqref{hydrostaticnavierstokes2} bear some similarity to the Prandtl equations, although in our case the viscosity is in the horizontal rather than the vertical direction, unlike the case of the Prandtl equations. We supplement system \eqref{hydrostaticnavierstokes1}-\eqref{hydrostaticnavierstokes2} with the following initial, boundary and matching conditions
\begin{equation} \label{boundarycondition}
u \lvert_{t = 0} = u_0, \quad v \lvert_{y = 0} = 0, \quad \lim_{y \rightarrow \infty} u (x,y,t) = U (x,t),
\end{equation}
where $U : \mathbb{T} \times [0,T] \rightarrow \mathbb{R}$ is the (given) matching outer flow such that
\begin{equation}
\partial_t U + U \partial_x U - \mu \partial_{xx} U + \partial_x P = 0,
\end{equation}
on the domain $\mathbb{T}$. In this paper, we will mainly consider the case $U \equiv 0$ which then implies that $P \equiv 0$. The main reason we make this assumption is for the conservation laws (which will be made precise below) to hold. Note that the background outer (far-field) flow $U$ need not be zero, it can also be equal to constant. Remarks on the nonconstant case will be made in Section \ref{pressuresection}, below.  

Let us first introduce the (hydrostatic) vorticity
\begin{equation}
\omega \coloneqq \partial_y u.
\end{equation}
One can check that the vorticity $\omega$ of a solution of the hydrostatic Navier-Stokes system \eqref{hydrostaticnavierstokes1}-\eqref{hydrostaticnavierstokes2} satisfies the following equation
\begin{equation} \label{vorticityequation}
\partial_t \omega + u \partial_x \omega + v \partial_y \omega - \mu \partial_{xx} \omega = 0.
\end{equation}
We note that formally (assuming sufficiently fast decay of $u$, or $u - U$ if $U \neq 0$), strong solutions of the hydrostatic Navier-Stokes equations \eqref{hydrostaticnavierstokes1}-\eqref{hydrostaticnavierstokes2} satisfy the following two (energy and enstrophy) balances
\begin{align}
&\frac{1}{2} \frac{d}{d t} \lVert u \rVert_{L^2}^2 + \mu \lVert \partial_x u \rVert_{L^2}^2 = 0, \label{energybalance} \\
&\frac{1}{2} \frac{d}{d t} \lVert \omega \rVert_{L^2}^2 + \mu \lVert \partial_x \omega \rVert_{L^2}^2 = 0. \label{enstrophybalance}
\end{align}
We then define the concept of anomalous dissipation for the equations \eqref{hydrostaticnavierstokes1}-\eqref{hydrostaticnavierstokes2} in the following definition. 
\begin{definition}
Let $\{ \mu_k \}_{k=1}^\infty$ be a sequence of viscosities such that $\mu_k \rightarrow 0$ and let $\{ (u_k, v_k) \}$ be a corresponding sequence of strong solutions to the hydrostatic Navier-Stokes equations \eqref{hydrostaticnavierstokes1}-\eqref{hydrostaticnavierstokes2} with the viscosities $\mu_k$ (but fixed $U$ and $P$, which we take to be zero in our case). Then we say that the sequence $\{ (u_k, v_k) \}$ exhibits anomalous dissipation of energy if
\begin{equation}
\limsup_{k \rightarrow \infty} \mu_k \int_0^T \int_\Omega \lvert \partial_x u_k \rvert^2 dx dy dt > 0.
\end{equation}
Moreover, we say that the sequence $\{ (u_k, v_k) \}$ exhibits anomalous dissipation of enstrophy if
\begin{equation}
\limsup_{k \rightarrow \infty} \mu_k \int_0^T \int_\Omega \lvert \partial_x \omega_k \rvert^2 dx dy dt > 0.
\end{equation}
\end{definition}
In this paper, we then prove the following result (see Definition \ref{weightedsobolevspacesdefinition} for a definition of the weighted Sobolev spaces $H^{s,m} (\Omega)$ that we use in this paper).
\begin{theorem} \label{mainresult}
Let $\{ \mu_k \}_{k=1}^\infty$ be a sequence of viscosities such that $\mu_k \rightarrow 0$. For any $u_0 \in H^{s,m} (\Omega)$ for $s \geq 4$ and $m > 1$ such that $u_0 \lvert_{y = 0}$ is not constant, the sequence of associated strong solutions $\{ (u_k, v_k) \}$ of the hydrostatic Navier-Stokes equations \eqref{hydrostaticnavierstokes1}-\eqref{hydrostaticnavierstokes2} (where for every $k$, the solution $(u_k, v_k)$ solves the system \eqref{hydrostaticnavierstokes1}-\eqref{hydrostaticnavierstokes2} with viscosity $\mu_k$), exhibits anomalous dissipation of either the energy or the enstrophy in a finite time $T > 0$.
\end{theorem}
\begin{remark}
We emphasise that Theorem \ref{mainresult} ensures that anomalous dissipation of at least one of the conserved quantities occurs, but that in principle both can occur at the same time. Moreover, this theorem identifies a very large class of initial data for which anomalous dissipation occurs. We mention that it might be possible to ensure that anomalous dissipation of energy occurs by choosing the initial data sufficiently carefully (using the energy identities \eqref{energybalance} and \eqref{enstrophybalance}), or vice versa. It is commonly stated in the literature (cf. \cite{eyink2024}) that boundary effects play a crucial role in turbulent flows. The results of this paper provide a first example of anomalous dissipation driven by boundary effects.
\end{remark}
In the case of three-dimensional isotropic turbulence (in the absence of boundaries), the equations of motion are the three-dimensional Navier-Stokes equations of an incompressible fluid
\begin{equation}
\partial_t \mathbf{u} + \mathbf{u} \cdot \nabla \mathbf{u} - \nu \Delta \mathbf{u} + \nabla p = 0, \quad \nabla \cdot \mathbf{u} = 0,
\end{equation}
where $\mathbf{u} : \mathbb{T}^3 \times [0,T] \rightarrow \mathbb{R}^3$ is the velocity field, $p : \mathbb{T}^3 \times [0,T] \rightarrow \mathbb{R}^3$ is the pressure and $\nu > 0$ is the viscosity. In the (Kolmogorov) theory of turbulence, as formulated for instance in \cite{kolmogorov1941,kolmogorov1941degeneration,kolmogorov1941local} (cf. \cite{frisch}), the zeroth law of turbulence states that in the vanishing viscosity limit $\nu \rightarrow 0$ the sequence of solutions $\{ \mathbf{u}_\nu \}$ of the Navier-Stokes equations as $\nu \rightarrow 0$ has the following property
\begin{equation}
\limsup_{\nu \rightarrow 0} \frac{\nu}{T} \int_0^T \int_\Omega \lvert \nabla \mathbf{u} \rvert^2 dx dy dt > 0,
\end{equation}
see for example \cite{frisch}. Note that this law is sometimes formulated using the limit inferior. Constructing a sequence of Leray-Hopf weak solutions of the Navier-Stokes equations (in the absence of forcing) with this property remains a major open problem of significant interest. The study of anomalous dissipation can be split into two cases, namely $T < \infty$ and $T = \infty$. The bulk of this paper is focused on the finite-time case, but in Section \ref{infinitetimesection} we will make some remarks on how the dissipation anomaly should be formulated in the infinite-time case. In particular, we demonstrate that in the infinite-time case it is crucial to formulate the dissipation anomaly in terms of the fluctuation around the (statistical) mean flow rather than the dissipation of the total flow. 

In recent years, the study of anomalous dissipation has attracted a lot of attention in the literature. A large body of work has been developed in the study of the passive scalar transport equation, which is given by 
\begin{equation}
\partial_t \rho + \mathbf{v} \cdot \nabla \rho - \kappa \Delta \rho = 0, 
\end{equation}
where $\rho : \mathbb{T}^d \times [0,T] \rightarrow \mathbb{R}$ is the passive scalar (also referred to as the density or tracer), $\mathbf{v}: \mathbb{T}^d \times [0,T] \rightarrow \mathbb{R}^d$ is an incompressible vector field and $\kappa > 0$ is the diffusivity. 
The first work establishing anomalous dissipation for the passive scalar transport equation is \cite{drivasanomalous}, in which they construct an example of a vector field and an initial datum for which anomalous dissipation using the mixing properties of the flow map. 

In \cite{colombo}, the authors constructed examples of anomalous dissipation in the full Onsager-supercritical range (i.e. $2 \alpha + \beta < 1$, where $\alpha$ is the spatial Hölder exponent of the density $\rho$, which is uniform in $\kappa$, while $\beta$ is the spatial Hölder exponent of the vector field $\mathbf{v}$). Note that for this result the vector field depends on the initial datum for the density. Moreover, they also showed that the vanishing viscosity limit does not select a unique solution of the transport equation. In this context, we also mention the result in \cite{huysmans}, where an example of a vector field was constructed such that for every initial datum there is only one solution which arises as a vanishing viscosity limit, but this solution is inadmissible due to increasing energy. 

In the paper \cite{elgindi2024}, an example of a vector field was found for which anomalous dissipation occurs for every (non-constant) initial datum, using a growth estimate of the $H^1$ norm of the passive scalar. An example of an autonomous vector field which exhibits anomalous dissipation was found in \cite{johansson2026}. Some of these results were used to prove anomalous dissipation for the 3D forced Navier-Stokes equations in \cite{brue2023,brue2024}. We also mention here that in \cite{hesschilds2025universal} a vector field was constructed for which total anomalous dissipation occurs for every non-constant initial datum. In \cite{hesschilds2025} also constructed a vector field which exhibits anomalous dissipation, Richardson dispersion and anomalous regularisation.

In the work \cite{armstrong}, a different approach to establishing anomalous dissipation for the advection-diffusion equation was introduced, namely by using methods of quantitative homogenisation. In \cite{armstrong}, the authors construct an example of a vector field for which anomalous dissipation occurs for all choices of non-constant initial data. Moreover, the anomalous dissipation of energy in this example does not occur at a single instant of time, unlike previous works. Subsequently, in the paper \cite{burczak2023} a vector field was constructed, which is a weak solution of the Euler equations and the associated passive scalar transport equation exhibits a dissipation anomaly. In a subsequent work \cite{burczak2026}, the optimal regularity of the passive scalar was achieved using methods of quantitative homogenisation. We also mention here the work \cite{bagnara}, in which it was shown that in the case of two-dimensional autonomous random vector fields (under nondegeneracy assumptions) anomalous dissipation does not occur. We note also that the dissipation anomaly is a very well-known property for the Burgers equation, and it has been studied in various papers of which we mention \cite{eyink2015,biryuk2001,boritchev2014,bec}.

The approach of this work is in part based on the literature studying the Prandtl equations, as well as the hydrostatic Navier-Stokes equations (also known as the primitive equations of oceanic and atmospheric dynamics). The Prandtl equations were first introduced in \cite{prandtl}. The local well-posedness of these equations under a monotonicity assumption was proved in \cite{oleinik1,oleinik2}, with later works being \cite{masmoudi2015,alexandre2015,kukavicalocal}. The monotonicity assumption was also used to prove the global existence of weak solutions (under a favourability assumption on the pressure) \cite{xin,xin2022}, the global regularity of these solutions was established in \cite{jiaprandtl}.

The ill-posedness of the Prandtl equations in Sobolev spaces (if the monotonicity assumption is not satisfied) was proved in \cite{gerard2010}. The local well-posedness in the analytic setting was shown in \cite{sammartino}, see also \cite{kukavica2013}. The finite-time blow-up in the analytic class was demonstrated in \cite{eprandtl}. Several results on the stability of blow-up for the Prandtl equations were obtained in \cite{collot2021,collot2022}. In \cite{grenier2019} examples of solutions of the Navier-Stokes equations were constructed for which the Prandtl ansatz is false in Sobolev spaces.

The primitive equations were first introduced in \cite{richardson}, for the purpose of numerical weather prediction. The mathematical analysis of these equations was initiated in \cite{lionsjl1,lionsjl2,lionsjl3}. The global well-posedness in the two-dimensional case was proved in \cite{bresch2D,breschuniqueness}. The uniqueness of Leray-Hopf weak solutions for $L^2$-initial data in the two-dimensional case was proved in \cite{li2026}. The local well-posedness of the three-dimensional viscous primitive equations was proved in \cite{guillen}. The global well-posedness in the three-dimensional viscous case was proved in \cite{cao} (and later \cite{kukavica2} for different boundary conditions). In the case of the 3D primitive equations with horizontal viscosity, the global well-posedness was established in \cite{cao2}. The nonuniqueness of very weak solutions for the viscous primitive equations was proved in \cite{boutrosnonuniqueness}.

In the inviscid setting of the primitive equations, the linear ill-posedness in Sobolev spaces was established in \cite{renardy}. Subsequently, the nonlinear ill-posedness of these equations in Sobolev spaces was shown in \cite{han}. The proof of the development of a finite-time singularity of the inviscid primitive equations was given in the works \cite{cao4,wong}, further results in this direction can be found in \cite{canulef}. The nonuniqueness of weak solutions was proved in \cite{chiodaroli,boutrosnonuniqueness,boutrosframework}. The local well-posedness in the analytic setting was proved in \cite{kukavicatemamvicolziane2}, where in \cite{ghoul} it was shown that in this setting rotation can prolong the lifespan of the solution.

Now we proceed to give an outline of this paper. In Section \ref{preliminariessection} we will first state some preliminary definitions and prove several lemmas that will be used throughout the paper. We will introduce the specific weighted Sobolev spaces that we will use, and prove several Hardy-type inequalities. We also prove several derivative estimates on the nonlinearities in the hydrostatic Navier-Stokes equations \eqref{hydrostaticnavierstokes1}-\eqref{hydrostaticnavierstokes2}. In Section \ref{localexistencesection} we will show that the hydrostatic Navier-Stokes equations are locally well-posed in weighted Sobolev spaces. In Section \ref{globalexistencesolution} we will show in fact that these solutions are global by obtaining global-in-time regularity estimates on the solution constructed in Section \ref{localexistencesection}. In Section \ref{proofmainresultsection} we will then prove Theorem \ref{mainresult}, which is the main result of this paper.

In Section \ref{pressuresection} we will briefly consider the case when $\partial_x P \neq 0$. In order to treat this case, one has to study the blow-up of the forced Burgers equation. To this end, in Theorem \ref{burgerstheorem} we provide a proof of the blow-up for the forced Burgers equation that to the knowledge of the authors, is new in the literature. The proof is related to some of the ideas in the work \cite{larios2016}.

In this paper, we will almost exclusively focus on anomalous dissipation in the finite-time setting. However, in Section \ref{infinitetimesection} we will make some remarks on what we believe is the natural definition of anomalous dissipation in the infinite-time setting. We will provide two examples, namely for the heat equation and the two-dimensional Navier-Stokes equations, which suggest that in the infinite-time setting one should define anomalous dissipation by means of the fluctuation around the (statistical) mean flow, rather than the total dissipation. We will make some concluding remarks in Section \ref{conclusion}.

\section{Preliminaries} \label{preliminariessection}
In this paper, we will ocassionally use a standard (Friedrichs) $C^\infty$ radial mollifier $\phi : \mathbb{R}^2 \rightarrow \mathbb{R}$ such that $\int_{\mathbb{R}^2} \phi (r) dx dy = 1$, where $r^2 = x^2 + y^2$. Moreover, for $\lambda > 0$ we define
\begin{equation}
\phi_\lambda (r) \coloneqq \frac{1}{\lambda^2} \phi \bigg( \frac{r}{\lambda} \bigg).
\end{equation}
We observe that the hydrostatic Navier-Stokes equations \eqref{hydrostaticnavierstokes1}-\eqref{hydrostaticnavierstokes2} with boundary conditions \eqref{boundarycondition} on the domain $\Omega$ are equivalent to the problem posed on the infinite cylinder $\mathbb{T} \times \mathbb{R}$ by means of an even extension for $u$ and an odd extension for $v$ with respect to the $y$-variable. These symmetries are preserved by the hydrostatic Navier-Stokes equations. In this paper, when we mollify the solution $u$ (and $v$) of equations \eqref{hydrostaticnavierstokes1}-\eqref{hydrostaticnavierstokes2}, we are implicitly considering the solution and equation on $\mathbb{T} \times \mathbb{R}$ with an even/odd-extension.

Let us introduce the weighted Sobolev spaces that we will use in this paper, in which we follow \cite{masmoudi2015}. We will use these spaces to prove the well-posedness of the hydrostatic Navier-Stokes equations. In the study of the well-posedness of the hydrostatic Navier-Stokes equations \eqref{hydrostaticnavierstokes1}-\eqref{hydrostaticnavierstokes2}, it is crucial to use weighted Sobolev spaces, in order to bound the (potential) growth of the vertical velocity as $y \rightarrow \infty$. 
\begin{definition} \label{weightedsobolevspacesdefinition}
We define the weighted Sobolev space $H^{s,\beta} (\mathbb{T} \times \mathbb{R}_+)$ as follows (for integer $s \geq 0$ and a real number $\beta \geq 0$)
\begin{equation}
\lVert f \rVert_{H^{s,\beta} (\Omega)}^2 \coloneqq \sum_{\alpha \in \mathbb{Z}^2, \; \lvert \alpha \rvert \leq s} \lVert (1 + y)^{\beta + \alpha_2} D^\alpha f \rVert_{L^2 (\Omega)}^2,
\end{equation}
where we are summing over nonnegative multi-indices $\alpha = (\alpha_1, \alpha_2)$. Then we define the space $H^{s,\beta} (\mathbb{T} \times \mathbb{R}_+)$ as follows
\begin{equation}
H^{s,\beta} (\mathbb{T} \times \mathbb{R}_+) \coloneqq \{ f \in L^2 (\mathbb{T} \times \mathbb{R}_+) \; \lvert \; \lVert f \rVert_{H^{s,\beta} (\Omega)} < \infty \}.
\end{equation}
\end{definition}
We first prove some elementary properties of these weighted Sobolev spaces that we will need later.
\begin{lemma}
Let $s$ be a nonnegative integer and let $m \geq 0$, then the space $H^{s,m} (\mathbb{T} \times \mathbb{R}_+)$ is a Hilbert space.
\end{lemma}
\begin{proof}
Let $\{ u_k \}_{k=1}^\infty$ be a Cauchy sequence in $H^{s,m} (\mathbb{T} \times \mathbb{R}_+)$, then for any multi-index $\alpha$ with $\lvert \alpha \rvert \leq s$, we have that $(1 + y)^{m + \alpha_2} D^\alpha u_k$ is a Cauchy sequence in $L^2 (\Omega)$, and therefore converges to an element $v_\alpha \in L^2 (\Omega)$. It is immediate that $D^\alpha u_k$ is also a Cauchy sequence in $L^2 (\Omega)$ and hence converges to $w_\alpha \in L^2 (\Omega)$, it is straightforward to see that $w_\alpha = D^\alpha u$ in the sense of weak derivatives (where $u$ is the limit of the sequence $\{ u_k \}$ in $L^2 (\Omega)$).  What we need to show is that $v_\alpha = (1 + y)^{m + \alpha_2} w_\alpha$, this can be seen as follows
\begin{align*}
\bigg\lVert \frac{v_\alpha}{(1 + y)^{m + \alpha_2}} - w_\alpha \bigg\rVert_{L^2 (\Omega)} &\lesssim \bigg\lVert \frac{v_\alpha}{(1 + y)^{m + \alpha_2}} - D^\alpha u_k \bigg\rVert_{L^2 (\Omega)} + \big\lVert w_\alpha - D^\alpha u_k \big\rVert_{L^2 (\Omega)} \xrightarrow[]{k \rightarrow \infty} 0,
\end{align*}
using the estimate $\bigg\lVert \frac{v_\alpha}{(1 + y)^{m + \alpha_2}} - D^\alpha u_k \bigg\rVert_{L^2 (\Omega)} \lesssim \lVert (1 + y)^{-m-\alpha_2} \rVert_{L^\infty (\Omega)} \big\lVert v_\alpha - (1 + y)^{m + \alpha_2} D^\alpha u_k \big\rVert_{L^2 (\Omega)}$, which goes to zero due to the properties of $v_\alpha$. Therefore $u$ belongs to $H^{s,m} (\Omega)$, which therefore is a complete Hilbert space, as it is straightforward to check the properties of the inner product
\begin{equation*}
(f,g)_{H^{s,\beta}} = \sum_{\alpha \in \mathbb{Z}^2, \, \lvert \alpha \rvert \leq s} ((1 + y)^{\beta + \alpha_2} D^\alpha f, (1 + y)^{\beta + \alpha_2} D^\alpha g)_{L^2}.
\end{equation*}
\end{proof}
Next, for the sake of completeness, we show a compactness result for the spaces $H^{s,m} (\Omega)$. It is shown in Lemma 6.2 in \cite{masmoudi2015} that these spaces are weakly compact, in the following we show that the embedding into $H^{s - 1, m - \epsilon} (\Omega)$ is strongly compact for any $\epsilon > 0$.
\begin{lemma} \label{compactnesslemma}
Let $\epsilon > 0$, and $\{ u_k \}_{k=1}^\infty$ be a bounded sequence in $H^{s,m} (\Omega )$, for $s \geq 1$ and $m > 0$. Then there exists a subsequence (which we also label as $\{ u_k \}_{k=1}^\infty$) such that $u_k \rightarrow u$ in $H^{s - 1,m - \epsilon} (\Omega)$.
\end{lemma}
\begin{proof}
By the weak compactness of the spaces $H^{s,m} (\Omega)$ mentioned before, we know there exists a subsequence $\{ u_k \}_{k=1}^\infty$ such that $u_k \rightharpoonup u$ in $H^{s,m} (\Omega)$. Moreover, we extract a diagonal subsequence such that $u_k \rightarrow u$ in $H^{s-\epsilon} (\mathbb{T} \times [0,n])$ for any $n \in \mathbb{N}$. We now show that $u_k \rightarrow u$ in $H^{s - 1,m - \epsilon} (\Omega)$. We know that $\lVert u_k \rVert_{H^{s,m}} \leq M$. Let us first fix a parameter $\eta > 0$, we notice that
\begin{equation}
\lVert u_k - u \rVert_{H^{s - 1,m - \epsilon} (\mathbb{T} \times [R, \infty))} \leq 2 M (1 + R)^{-\epsilon}.
\end{equation}
Now for any $\eta > 0$ we choose $R$ sufficiently large (depending on $\eta$) such that $\lVert u_k - u \rVert_{H^{s - 1,m - \epsilon} (\mathbb{T} \times [R, \infty))} \leq \frac{\eta}{2}$. Because we know that the sequence $\{ u_k \}_{k=1}^\infty$ converges strongly on any finite subdomain, there exists a $K \in \mathbb{N}$ (which depends on $\eta$) such that if $k \geq K$ we have $\lVert u_k - u \rVert_{H^{s - 1,m - \epsilon} (\mathbb{T} \times [0, R))} \leq \frac{\eta}{2}$ and therefore we deduce
\begin{equation*}
\lVert u_k - u \rVert_{H^{s - 1,m - \epsilon} (\Omega)} \leq \eta,
\end{equation*}
if $k \geq K$. Therefore $u_k \rightarrow u$ in $H^{s-1, m-\epsilon} (\Omega)$ which is what we had to show.
\end{proof}

Now we recall the following Hardy-type inequalities, which can be found in \cite[Lemma B.1]{masmoudi2015}.

\begin{lemma} \label{hardylemma}
Let $f \in H^{1,m} (\Omega)$ and assume that $\lim_{y \rightarrow \infty} \big[ (1+y)^{2m+1} \lvert f \rvert^2 \big] = 0$. If $m > -\frac{1}{2}$ we have
\begin{align}
\lVert (1 + y)^m f \rVert_{L^2 (\Omega)} \lesssim \lVert (1 + y)^{m+1} \partial_y f \rVert_{L^2 (\Omega)}. \label{hardyestimate1}
\end{align}
On the other hand, if $m < - \frac{1}{2}$, it holds that
\begin{equation}
\lVert (1 + y)^m f \rVert_{L^2 (\Omega)} \lesssim \lVert f \rvert_{y = 0} \rVert_{L^2 (\mathbb{T})} + \lVert (1 + y)^{m+1} \partial_y f \rVert_{L^2 (\Omega)}. \label{hardyestimate2}
\end{equation}
\end{lemma}
For the sake of completeness, we provide a proof.
\begin{proof}
First we consider the case $m > - \frac{1}{2}$. By integrating by parts, one can derive that
\begin{align*}
\int_\Omega (1 + y)^{2m} \lvert f \rvert^2 dx dy = \frac{1}{2 m + 1} \int_{\mathbb{T}} (1 + y)^{2m + 1} \lvert f(x,y) \rvert^2 dx \bigg\lvert^{y=\infty}_{y=0} - \frac{2}{2m + 1} \int_\Omega (1 + y)^{2m+1} f \partial_y f dx dy.
\end{align*}
As $(1 + y)^{2m + 1} \lvert f \rvert^2$ vanishes as $y \rightarrow \infty$, we can then show that 
\begin{align*}
\int_\Omega (1 + y)^{2m} \lvert f \rvert^2 dx dy &+ \frac{1}{2 m + 1} \int_{\mathbb{T}} \lvert f(x,0) \rvert^2 dx \\
&\lesssim \frac{1}{4} \int_\Omega (1 + y)^{2m} \lvert f \rvert^2 dx dy + \frac{4}{(2m + 1)^2} \int_\Omega (1 + y)^{2m+2} \lvert \partial_y f \rvert^2 dx dy.
\end{align*}
Rearranging this inequality yields estimate \eqref{hardyestimate1}.

Now we turn to the case $m < - \frac{1}{2}$, we have
\begin{align*}
\int_\Omega (1 + y)^{2m} \lvert f \rvert^2 dx dy = \frac{1}{2 m + 1} \int_{\mathbb{T}} (1 + y)^{2m + 1} \lvert f(x,y) \rvert^2 dx \bigg\lvert^{y=\infty}_{y=0} - \frac{2}{2m + 1} \int_\Omega (1 + y)^{2m+1} f \partial_y f dx dy.
\end{align*}
This then gives
\begin{align*}
\int_\Omega (1 + y)^{2m} \lvert f \rvert^2 dx dy &\lesssim \frac{1}{\lvert 2 m + 1 \rvert} \int_{\mathbb{T}} \lvert f(x,0) \rvert^2 dx + \frac{1}{4} \int_\Omega (1 + y)^{2m} \lvert f \rvert^2 dx dy \\
&+ \frac{4}{(2m + 1)^2} \int_\Omega (1 + y)^{2m+2} \lvert \partial_y f \rvert^2 dx dy.
\end{align*}
Rearranging this expression gives inequality \eqref{hardyestimate2}.
\end{proof}
\begin{remark}
Note that the same proof also gives the following inequality if $m > - \frac{1}{4}$
\begin{align} \label{L4Hardyinequality}
\lVert (1 + y)^m f \rVert_{L^4 (\Omega)} \lesssim \lVert (1 + y)^{m+1} \partial_y f \rVert_{L^4 (\Omega)}.
\end{align}
This can be seen by writing the identity (assuming that $\lim_{y \rightarrow \infty} \big[ (1+y)^{4m+1} \lvert f \rvert^4 \big] = 0$)
\begin{align*}
\int_\Omega (1 + y)^{4m} \lvert f \rvert^4 dx dy = \frac{1}{4 m + 1} \int_{\mathbb{T}} (1 + y)^{4m + 1} \lvert f(x,y) \rvert^4 dx \bigg\lvert^{y=\infty}_{y=0} - \frac{3}{4m + 1} \int_\Omega (1 + y)^{4m+1} f^3 \partial_y f dx dy.
\end{align*}
Applying Young's inequality gives the estimate. In general, these inequalities are true for the space $L^p (\Omega)$ (so not only for $L^2 (\Omega)$) for any $2 \leq p < \infty$.
\end{remark}
Next we introduce a smooth $C^\infty$ nonincreasing cutoff function $\chi : [0,\infty) \rightarrow [0,1]$ such that
\begin{equation}
	\chi (y) = \begin{cases}
		1, \quad y \leq 1, \\
		0, \quad y \geq 2.
	\end{cases}
\end{equation}
Then we define
\begin{equation} \label{cutofffunction}
	\chi_R (y) \coloneqq \chi \bigg( \frac{y}{R} \bigg),
\end{equation}
for $R > 0$.
\begin{lemma} \label{vboundlemma}
Let $u \in L^2 (\Omega)$ be a function such that $(1 + y)^m \partial_x u, \partial_{xx} u \in L^2 (\Omega)$ and assume that $m > 1$. Let us define $v = - \int_0^y \partial_x u dy'$, then it follows that $v \in L^\infty (\Omega)$, and we have the following estimate
\begin{equation}
\lVert v \rVert_{L^\infty (\Omega)} \lesssim \lVert (1 + y)^m \partial_x u \rVert_{L^2 (\Omega)}^{1/2} \lVert \partial_{xx} u \rVert_{L^2 (\Omega)}^{1/2}.
\end{equation}
\end{lemma}
\begin{proof}
We first deduce the following estimate
\begin{align*}
\lvert v(x,y) \rvert &\lesssim \int_0^\infty \lvert \partial_x u \rvert dy \lesssim \int_0^\infty \lVert \partial_x u (\cdot, y) \rVert_{L^\infty (\mathbb{T})} dy \\
&\lesssim \int_0^\infty \lVert \partial_x u (\cdot, y) \rVert_{L^2 (\mathbb{T})}^{1/2} \lVert \partial_{xx} u (\cdot, y) \rVert_{L^2 (\mathbb{T})}^{1/2} dy,
\end{align*}
where we have used the Agmon inequality in the one-dimensional case.
We can estimate this term as follows (by Hölder's inequality in the $y$-coordinate)
\begin{align*}
\int_0^\infty &(1 + y)^{-m/2}  \lVert (1 + y)^m \partial_x u (\cdot, y) \rVert_{L^2 (\mathbb{T})}^{1/2} \lVert \partial_{xx} u (\cdot, y) \rVert_{L^2 (\mathbb{T})}^{1/2} dy \\
&\lesssim \lVert (1 + y)^{-m/2} \rVert_{L^2 (\mathbb{R}_+)} \big\lVert \lVert (1 + y)^m \partial_x u (\cdot, y) \rVert_{L^2 (\mathbb{T})}^{1/2} \big\rVert_{L^4 ([0,\infty))} \big\lVert \lVert \partial_{xx} u (\cdot, y) \rVert_{L^2 (\mathbb{T})}^{1/2} \big\rVert_{L^4 ([0,\infty))} \\
&\lesssim \lVert (1 + y)^m \partial_x u \rVert_{L^2 (\Omega)}^{1/2} \lVert \partial_{xx} u \rVert_{L^2 (\Omega)}^{1/2}.
\end{align*}
Note that from the assumption $m > 1$ it follows that $\lVert (1 + y)^{-m/2} \rVert_{L^2 (\mathbb{R}_+)} < \infty$. Therefore we conclude that
\begin{equation*}
\lVert v \rVert_{L^\infty (\Omega)} \lesssim \lVert (1 + y)^m \partial_x u \rVert_{L^2 (\Omega)}^{1/2} \lVert \partial_{xx} u\rVert_{L^2 (\Omega)}^{1/2},
\end{equation*}
which is what we had to show. Note that the constant depends on $m$. Although this has been omitted in the above, one could have first proved this inequality for the function $u_R \coloneqq \chi_R u$ and then send $R \rightarrow \infty$.
\end{proof}
\begin{corollary} \label{vboundcorollary}
Let $u \in L^2 (\Omega)$ such that $(1 + y)^m \partial_{xx} u, \partial_x^3 u \in L^2 (\Omega)$, for some $m > 1$. Define $v = - \int_0^y \partial_x u dy'$. Then for $\partial_x v$ we have the following estimate
\begin{equation}
\lVert \partial_x v \rVert_{L^\infty (\Omega)} \lesssim \lVert (1 + y)^m \partial_{xx} u \rVert_{L^2 (\Omega)}^{1/2} \lVert \partial_x^3 u \rVert_{L^2 (\Omega)}^{1/2}.
\end{equation}
\end{corollary}
The proof of Corollary \ref{vboundcorollary} proceeds in a similar way as the proof of Lemma \ref{vboundlemma}.
Now we state and prove several estimates on the derivatives of the advection terms in weighted Sobolev spaces.
\begin{lemma} \label{horizontaladvectionlemma}
Let $u \in L^\infty ((0,T); H^{k+1,m} (\Omega))$ and $\partial_x u \in L^2 ((0,T); H^{k+1,m} (\Omega))$ with $m > 1$ and $k \geq 2$. We define $v = - \int_0^y \partial_x u dy'$. Then for a multi-index $\alpha = (\alpha_1, \alpha_2)$ with $\lvert \alpha \rvert = k + 1$, we have the following estimate
\begin{align}
\bigg\lvert \int_\Omega (1 + y)^{2m + 2\alpha_2} \partial^\alpha (u \partial_x u) \cdot \partial^\alpha u dx dy \bigg\rvert &\lesssim \big(\lVert u \rVert_{H^{k,m}}^2 + \lVert \partial_x u \rVert_{L^\infty}^2 + \lVert (1 + y)^2 \partial_y^2 \partial_x u \rVert_{L^2}^2 + \lVert \partial_x u \rVert_{H^{2,m}}^2 + 1 \big) \nonumber \\
&\cdot \lVert u \rVert_{H^{k+1,m}}^2 + \frac{\mu}{4} \lVert (1 + y)^{m + \alpha_2} \partial^\alpha \partial_x u \rVert_{L^2}^2. \label{horizontaladvectionestimate}
\end{align}
\end{lemma}
\begin{proof}
We split the proof in two cases, which are $\alpha_1 \geq 1$ and $\alpha_1 = 0$. \\
\textbf{Case 1 ($\mathbf{\alpha_1 \geq 1}$):} 
We first introduce a new multi-index $\beta = (\alpha_1 - 1, \alpha_2)$. We have to estimate the following sum of terms
\begin{align*}
\sum_{\gamma \leq \beta} \int_\Omega (1 + y)^{2m + 2 \beta_2} \partial^\gamma u \partial^{\beta - \gamma} \partial_x u \partial^{\alpha} \partial_x u dx dy.
\end{align*}
Note that throughout this proof we will not track the precise numerical constants, as we will not need it later on. We distinguish several cases (depending on the magnitude of $\gamma$):
\begin{enumerate}
    \item If $\lvert \gamma \rvert \leq k - 2$: Then we have:
    \begin{equation*}
    \lVert (1 + y)^{m + \gamma_2} \partial^\gamma u \rVert_{L^\infty} \lesssim \lVert u \rVert_{H^{k,m}}.
    \end{equation*}
    This can be seen by considering the function $f \coloneqq (1 + y)^{m + \gamma_2} \partial^\gamma u$ and using the embedding $H^2 (\Omega) \hookrightarrow L^\infty (\Omega)$. Therefore, we have
    \begin{align*}
    \bigg\lvert &\int_\Omega (1 + y)^{2m + 2 \beta_2} \partial^\gamma u \partial^{\beta - \gamma} \partial_x u \partial^{\alpha} \partial_x u dx dy \bigg\rvert \\
    &\lesssim \lVert u \rVert_{H^{k,m}} \lVert (1 + y)^{\beta_2 - \gamma_2} \partial^{\beta - \gamma} \partial_x u \rVert_{L^2} \lVert (1 + y)^{m + \alpha_2} \partial^\alpha \partial_x u \rVert_{L^2} \\
    &\lesssim \frac{1}{\mu} \lVert u \rVert_{H^{k,m}}^2 \lVert u \rVert_{H^{k+1,m}}^2 + \frac{\mu}{100} \lVert (1 + y)^{m + \alpha_2} \partial^\alpha \partial_x u \rVert_{L^2}^2.
    \end{align*}
    \item If $\lvert \gamma \rvert = k - 1$: We can derive the following inequality
    \begin{align*}
    \bigg\lvert &\int_\Omega (1 + y)^{2m + 2 \beta_2} \partial^\gamma u \partial^{\beta - \gamma} \partial_x u \partial^{\alpha} \partial_x u dx dy \bigg\rvert \\
    &\lesssim \lVert (1 + y)^{m + \gamma_2} \partial^\gamma u \rVert_{L^\infty} \lVert u \rVert_{H^{2,m}} \lVert (1 + y)^{m + \alpha_2} \partial^\alpha \partial_x u \rVert_{L^2} \\
    &\lesssim \lVert u \rVert_{H^{2,m}} \lVert u \rVert_{H^{k+1,m}} \lVert (1 + y)^{m + \alpha_2} \partial^\alpha \partial_x u \rVert_{L^2} \\
    &\lesssim \frac{1}{\mu} \lVert u \rVert_{H^{2,m}}^2 \lVert u \rVert_{H^{k+1,m}}^2 + \frac{\mu}{100} \lVert (1 + y)^{m + \alpha_2} \partial^\alpha \partial_x u \rVert_{L^2}^2,
    \end{align*}
    where as before we have used the Sobolev embedding theorem in the following form
    \begin{equation*}
    \lVert (1 + y)^{m + \gamma_2} \partial^\gamma u \rVert_{L^\infty} \lesssim \lVert u \rVert_{H^{k+1,m}}.
    \end{equation*}
    \item If $\lvert \gamma \rvert = k$: Then we have
    \begin{align*}
    \bigg\lvert &\int_\Omega (1 + y)^{2m + 2 \beta_2} \partial^\beta u \partial_x u \partial^{\alpha} \partial_x u dx dy \bigg\rvert \lesssim \lVert \partial_x u \rVert_{L^\infty} \lVert (1 + y)^{m + \alpha_2} \partial^\beta u \rVert_{L^2} \lVert (1 + y)^{m + \alpha_2} \partial^\alpha \partial_x u \rVert_{L^2} \\
    &\lesssim \frac{1}{\mu} \lVert \partial_x u \rVert_{L^\infty}^2 \lVert (1 + y)^{m + \alpha_2} \partial^\beta u \rVert_{L^2}^2 + \frac{\mu}{100} \lVert (1 + y)^{m + \alpha_2} \partial^\alpha \partial_x u \rVert_{L^2}^2.
    \end{align*}
\end{enumerate}
This completes the proof of case 1. \\
\textbf{Case 2 ($\mathbf{\alpha_1 = 0}$):} We now need to treat the following term:
\begin{align*}
\sum_{l=0}^{k+1} \int_\Omega (1 + y)^{2m + 2 k + 2} \partial_y^l u \partial_y^{k-l} \partial_x u \partial_y^{k+1} u dx dy.
\end{align*}
Again we will split the proof of the estimate into several subcases:
\begin{enumerate}
    \item If $l \leq k - 2$: Then we can bound
    \begin{align*}
    \bigg\lvert &\int_\Omega (1 + y)^{2m + 2 k + 2} \partial_y^l u \partial_y^{k + 1 -l} \partial_x u \partial_y^{k + 1} u dx dy \bigg\rvert \\
    &\lesssim \lVert (1 + y)^{m + l} \partial_y^l u \rVert_{L^\infty} \lVert (1 + y)^{k + 1 -l} \partial_y^{k + 1 -l} \partial_x u \rVert_{L^2} \lVert (1 + y)^{m + k + 1} \partial_y^{k + 1} u \rVert_{L^2} \\
    &\lesssim \lVert u \rVert_{H^{k,m}} \lVert u \rVert_{H^{k+1,m}} \lVert \partial_x u \rVert_{H^{k+1,m}}.
    \end{align*}
    \item If $l = k - 1$: We estimate
    \begin{align*}
    \bigg\lvert &\int_\Omega (1 + y)^{2m + 2 k + 2} \partial_y^{k - 1} u \partial_y^{2} \partial_x u \partial_y^{k + 1} u dx dy \bigg\rvert \\
    &\lesssim \lVert (1 + y)^{m + k - 1} \partial_y^{k-1} u \rVert_{L^\infty} \lVert (1 + y)^2 \partial_y^2 \partial_x u \rVert_{L^2} \lVert (1 + y)^{m + k + 1} \partial_y^{k + 1} u \rVert_{L^2} \\
    &\lesssim \lVert (1 + y)^2 \partial_y^2 \partial_x u \rVert_{L^2} \lVert (1 + y)^{m + k + 1} \partial_y^{k + 1} u \rVert_{L^2} \lVert u \rVert_{H^{k+1,m}}.
    \end{align*}
    Once again we apply Young's inequality to control these terms.
    \item If $l = k$: We derive the following bound
    \begin{align*}
    \bigg\lvert &\int_\Omega (1 + y)^{2m + 2 k + 2} \partial_y^k u \partial_x \partial_y u \partial_y^{k + 1} u dx dy \bigg\rvert \\
    &\lesssim \lVert (1 + y)^{m + k + 1} \partial_y^{k+1} u \rVert_{L^2} \lVert (1 + y)^{m + k} \partial_y^k u \rVert_{L^4} \lVert (1 + y) \partial_{xy} u \rVert_{L^4} \\
    &\lesssim \lVert \partial_x u \rVert_{H^{2,m}} \lVert u \rVert_{H^{k+1,m}}^2,
    \end{align*}
    where we have used the Ladyzhenskaya inequality for the function $(1 + y)^{m + k} \partial_y^k u$. 
    \item If $l = k + 1$: We have
    \begin{align*}
    \bigg\lvert &\int_\Omega (1 + y)^{2m + 2 k + 2} \partial_y^{k + 1} u \partial_x u \partial_y^{k + 1} u dx dy \bigg\rvert \lesssim \lVert \partial_x u \rVert_{L^\infty} \lVert (1 + y)^{m + k + 1} \partial_y^{k + 1} u \rVert_{L^2}^2.
    \end{align*}
\end{enumerate}
Collecting all these estimates gives us inequality \eqref{horizontaladvectionestimate}. 
\end{proof}
Now we will estimate the contribution from the vertical part of the advection term.
\begin{lemma} \label{verticaladvectionlemma}
Let $k \geq 2$ and $m > 1$, and let $u \in L^\infty ((0,T); H^{k+1,m} (\Omega))$, $\partial_x u \in L^2 ((0,T); H^{k+1,m} (\Omega))$ with $(1 + y)^{m + k + 2} \partial_y^{k+2} u \in L^2 (\Omega \times (0,T))$. Moreover, we introduce $v = - \int_0^y \partial_x u dy'$. Let $\alpha = (\alpha_1, \alpha_2)$ be a multi-index such that $\lvert \alpha \rvert = k + 1$. Then we have
\begin{align}
\bigg\lvert \int_\Omega (1 + y)^{2m + 2 \alpha_2} \partial^\alpha (v \partial_y u) \cdot \partial^\alpha u dx dy \bigg\rvert &\lesssim \big(\lVert u \rVert_{H^{k,m}}^2 + \lVert \partial_x u \rVert_{H^{k,m}}^2 + \lVert u \rVert_{H^{2,m}}^4 + \lVert v \rVert_{L^\infty} + 1 \big) \lVert u \rVert_{H^{k+1,m}}^2 \nonumber \\
&+ \frac{\mu}{4} \lVert \partial_x u \rVert_{H^{k+1,m}}^2.
\end{align}
\end{lemma}
\begin{proof}
As in the proof of the previous lemma, we will split the proof into two cases, namely $\alpha_1 \geq 1$ and $\alpha_1 = 0$. \\
\textbf{Case 1 ($\mathbf{\alpha_1 \geq 1}$):} We define $\beta = (\alpha_1 - 1, \alpha_2)$ and we need to estimate the terms
\begin{align*}
\sum_{\gamma \leq \beta} \int_\Omega (1 + y)^{2m + 2 \beta_2} \partial^\gamma v \partial^{\beta - \gamma} \partial_y u \partial^{\alpha} \partial_x u dx dy.
\end{align*}
Again as before, we consider several subcases:
\begin{enumerate}
    \item If $\lvert \gamma \rvert \leq k - 2$: We first want to show that
    \begin{equation} \label{vLinftybound}
    \lVert (1 + y)^{\gamma_2 - 1} \partial^\gamma v \rVert_{L^\infty} \lesssim \lVert u \rVert_{H^{k,m}}. 
    \end{equation}
    First, if $\gamma_2 \geq 1$, we can write $\partial^\gamma v = \partial_x \partial^{(\gamma_1, \gamma_2 - 1)} u$, then estimate \eqref{vLinftybound} follows from the Sobolev embedding theorem. In the case that $\gamma_2 = 0$ we have
    \begin{align*}
    \bigg\lVert \frac{\partial_x^{\lvert \gamma \rvert} v}{1 + y} \bigg\rVert_{L^\infty} \lesssim \lVert \partial_x^{\lvert \gamma \rvert + 1} u \rVert_{L^\infty} \lesssim \lVert \partial_x u \rVert_{H^{k,m}}.
    \end{align*}
    Therefore, we have
    \begin{align*}
    \bigg\lvert &\int_\Omega (1 + y)^{2m + 2 \beta_2} \partial^\gamma v \partial^{\beta - \gamma} \partial_y u \partial^{\alpha} \partial_x u dx dy \bigg\rvert \\
    &\lesssim \lVert (1 + y)^{\gamma_2 - 1} \partial^\gamma v \rVert_{L^\infty} \lVert (1 + y)^{m + \beta_2 - \gamma_2 + 1} \partial^{\beta - \gamma} \partial_y u \rVert_{L^2} \lVert (1 + y)^{m + \beta_2} \partial^{\alpha} \partial_x u \rVert_{L^2} \\
    &\lesssim (\lVert u \rVert_{H^{k,m}} + \lVert \partial_x u \rVert_{H^{k,m}}) \lVert u \rVert_{H^{k+1,m}} \lVert (1 + y)^{m + \beta_2} \partial^{\alpha} \partial_x u \rVert_{L^2}.
    \end{align*}
    \item If $\lvert \gamma \rvert = k - 1$: We again consider two cases. If $\gamma_2 \geq 1$, we have
    \begin{align*}
    \bigg\lvert &\int_\Omega (1 + y)^{2m + 2 \beta_2} \partial^{(\gamma_1 + 1, \gamma_2 - 1)} u \partial^{\beta - \gamma} \partial_y u \partial^{\alpha} \partial_x u dx dy \bigg\rvert \\
    &\lesssim \lVert (1 + y)^{m + \gamma_2 - 1} \partial^{(\gamma_1 + 1, \gamma_2 - 1)} u \rVert_{L^\infty} \lVert (1 + y)^{1 + \beta_2 - \gamma_2} \partial^{\beta - \gamma} \partial_y u \rVert_{L^2} \lVert (1 + y)^{m + \beta_2} \partial^\alpha \partial_x u \rVert_{L^2} \\
    &\lesssim \lVert u \rVert_{H^{2,m}}  \lVert u \rVert_{H^{k+1,m}} \lVert (1 + y)^{m + \beta_2} \partial^\alpha \partial_x u \rVert_{L^2}.
    \end{align*}
    Now if $\gamma_2 = 0$, then by reasoning as before and by using the two-dimensional Agmon inequality we have
    \begin{align*}
    \bigg\lVert \frac{\partial_x^{k - 1} v}{1 + y} \bigg\rVert_{L^\infty} \lesssim \lVert \partial_x^k u \rVert_{L^\infty} \lesssim \lVert \partial_x u \rVert_{H^{k-1,m}}^{1/2} \lVert \partial_x u \rVert_{H^{k+1,m}}^{1/2}.
    \end{align*}
    This then leads to
    \begin{align*}
    \bigg\lvert &\int_\Omega (1 + y)^{2m + 2 \beta_2} \partial_x^{k-1} v \partial^{\beta - \gamma} \partial_y u \partial^{\alpha} \partial_x u dx dy \bigg\rvert \lesssim \bigg\lVert \frac{\partial_x^{k - 1} v}{1 + y} \bigg\rVert_{L^\infty} \lVert u \rVert_{H^{2,m}} \lVert (1 + y)^{m + \beta_2} \partial^\alpha \partial_x u \rVert_{L^2} \\
    &\lesssim \lVert \partial_x u \rVert_{H^{k-1,m}}^{1/2} \lVert \partial_x u \rVert_{H^{k+1,m}}^{1/2} \lVert u \rVert_{H^{2,m}} \lVert (1 + y)^{m + \beta_2} \partial^\alpha \partial_x u \rVert_{L^2} \\
    &\lesssim \frac{1}{\mu} \lVert u \rVert_{H^{2,m}}^4 \lVert u \rVert_{H^{k,m}}^2 + \frac{\mu}{100} \lVert (1 + y)^{m + \beta_2} \partial^\alpha \partial_x u \rVert_{L^2}^2.
    \end{align*}
    \item If $\lvert \gamma \rvert = k$: We can derive the following inequality
    \begin{equation*}
    \lVert (1 + y)^{m + \beta_2 - 1} \partial^\beta v \rVert_{L^4} \lesssim \lVert \partial_x u \rVert_{H^{k-1,m}}^{1/2} \lVert \partial_x u \rVert_{H^{k,m}}^{1/2},
    \end{equation*}
    this follows by the Ladyzhenskaya inequality if $\beta_2 \geq 1$. If $\beta_2 = 0$, we have
    \begin{equation*}
    \lVert (1 + y)^{m - 1} \partial_x^k v \rVert_{L^4} \lesssim \lVert (1 + y)^m \partial_x^{k+1} u \rVert_{L^4} \lesssim \lVert \partial_x u \rVert_{H^{k,m}}^{1/2} \lVert \partial_x u \rVert_{H^{k+1,m}}^{1/2},
    \end{equation*}
    due to inequality \eqref{L4Hardyinequality}. Therefore, we have
    \begin{align*}
    \bigg\lvert &\int_\Omega (1 + y)^{2m + 2 \beta_2} \partial^\beta v \partial_y u \partial^{\alpha} \partial_x u dx dy \bigg\rvert \\
    &\lesssim \lVert (1 + y) \partial_y u \rVert_{L^4} \lVert \partial_x u \rVert_{H^{k,m}}^{1/2} \lVert \partial_x u \rVert_{H^{k+1,m}}^{1/2} \lVert (1 + y)^{m + \beta_2} \partial^{\alpha} \partial_x u \rVert_{L^2} \\
    &\lesssim \frac{\mu}{100} \lVert \partial_x u \rVert_{H^{k+1,m}}^2 + \frac{1}{\mu}\lVert u \rVert_{H^{2,m}}^4 \lVert u \rVert_{H^{k+1,m}}^2.
    \end{align*}
\end{enumerate}
\textbf{Case 2 ($\mathbf{\alpha_1 = 0}$):} We have to bound the following sum of terms
\begin{align*}
\sum_{l=0}^{k+1} &\int_\Omega (1 + y)^{2m + 2 k + 2} \partial_y^l v \partial_y^{k-l + 2} u \partial_y^{k+1} u dx dy \\
&= \int_\Omega (1 + y)^{2m + 2 k + 2} v \partial_y^{k + 2} u \partial_y^{k+1} u dx dy - \sum_{l=1}^{k+1} \int_\Omega (1 + y)^{2m + 2 k + 2} \partial_y^{l-1} \partial_x u \partial_y^{k-l + 2} u \partial_y^{k+1} u dx dy.
\end{align*}
Once again, we split into the various subcases:
\begin{enumerate}
    \item If $l = 0$: We introduce a factor $\chi_R$, and we will take the limit $R \rightarrow \infty$ afterwards, such that we will converge to the integral $\int_\Omega (1 + y)^{2m + 2 k + 2} v \partial_y^{k + 2} u \partial_y^{k+1} u dx$ afterwards. We have
    \begin{align*}
    \int_\Omega &\chi_R (1 + y)^{2m + 2 k + 2} v \partial_y^{k + 2} u \partial_y^{k+1} u dx dy = \int_\Omega \chi_R (1 + y)^{2m + 2 k + 2} \partial_x u (\partial_y^{k + 1} u)^2 dx dy \\
    &- (2m + 2k + 2) \int_\Omega \chi_R (1 + y)^{2m + 2 k + 1} v (\partial_y^{k+1} u)^2 dx dy \\
    &- \int_\Omega \chi_R' (1 + y)^{2m + 2 k + 2} v (\partial_y^{k+1} u)^2 dx dy.
    \end{align*}
    We therefore obtain the estimate
    \begin{align*}
    \bigg\lvert \int_\Omega &\chi_R (1 + y)^{2m + 2 k + 2} v \partial_y^{k + 2} u \partial_y^{k+1} u dx dy \bigg\rvert \lesssim \lVert \partial_x u \rVert_{L^\infty} \lVert (1 + y)^{m + k + 1} \partial_y^{k + 1} u \rVert_{L^2}^2 \\
    &+ \lVert v \rVert_{L^\infty} \lVert (1 + y)^{m + k + 1} \partial_y^{k + 1} u \rVert_{L^2}^2.
    \end{align*}
    \item If $1 \leq l \leq k - 2$: We can obtain the following estimate
    \begin{align*}
    \bigg\lvert &\int_\Omega (1 + y)^{2m + 2 k + 2} \partial_y^{l-1} \partial_x u \partial_y^{k-l + 2} u \partial_y^{k+1} u dx dy \bigg\rvert \\
    &\lesssim \lVert (1 + y)^{l-1} \partial_y^{l-1} \partial_x u \rVert_{L^\infty}  \lVert (1 + y)^{m+ k - l + 2} \partial_y^{k-l + 2} u \rVert_{L^2} \lVert (1 + y)^{m + k + 1} \partial_y^{k+1 } u \rVert_{L^2} \\
    &\lesssim \lVert u \rVert_{H^{k,m}} \lVert (1 + y)^{m+ k - l + 2} \partial_y^{k-l + 2} u \rVert_{L^2} \lVert (1 + y)^{m + k + 1} \partial_y^{k+1 } u \rVert_{L^2} \\
    &\lesssim \lVert u \rVert_{H^{k,m}} \lVert u \rVert_{H^{k+1,m}}^2. 
    \end{align*}
    \item If $l = k - 1$: We can estimate that
    \begin{align*}
    \bigg\lvert &\int_\Omega (1 + y)^{2m + 2 k + 2} \partial_y^{k-2} \partial_x u \partial_y^3 u \partial_y^{k+1} u dx dy \bigg\rvert \\
    &\lesssim \bigg\lvert \int_\Omega (1 + y)^{2m + 2 k + 2} \partial_y^{k-2} u \partial_y^3 \partial_x u \partial_y^{k+1} u dx dy \bigg\rvert + \bigg\lvert \int_\Omega (1 + y)^{2m + 2 k + 2} \partial_y^{k-2} u \partial_y^3 u \partial_y^{k+1} \partial_x u dx dy \bigg\rvert \\
    &\lesssim \lVert (1 + y)^{m + k - 2} \partial_y^{k-2} u \rVert_{L^\infty} \bigg(\lVert (1 + y)^3 \partial_x \partial_y^3 u \rVert_{L^2} \lVert (1 + y)^{m + k + 1} \partial_y^{k+1 } u \rVert_{L^2} \\
    &+ \lVert (1 + y)^3 \partial_y^3 u \rVert_{L^2} \lVert (1 + y)^{m + k + 1} \partial_x \partial_y^{k+1 } u \rVert_{L^2} \bigg) \\
    &\lesssim \lVert u \rVert_{H^{k,m}} \lVert u \rVert_{H^{k+1,m}} \lVert \partial_x u \rVert_{H^{k+1,m}}.
    \end{align*}
    \item If $l = k $: We obtain the following bound
    \begin{align*}
    \bigg\lvert &\int_\Omega (1 + y)^{2m + 2 k + 2} \partial_y^{k-1} \partial_x u \partial_y^2 u \partial_y^{k+1} u dx dy \bigg\rvert \\
    &\lesssim \lVert (1 + y)^{m + k - 1} \partial_y^{k-1} \partial_x u \rVert_{L^\infty} \lVert (1 + y)^2 \partial_y^2 u \rVert_{L^2} \lVert (1 + y)^{m + k + 1} \partial_y^{k+1} u \rVert_{L^2} \\
    &\lesssim \lVert \partial_x u \rVert_{H^{k+1,m}} \lVert (1 + y)^2 \partial_y^2 u \rVert_{L^2} \lVert (1 + y)^{m + k + 1} \partial_y^{k+1} u \rVert_{L^2},
    \end{align*}
    where again we use Young's inequality.
    \item If $l = k + 1$: We can estimate the term as follows
    \begin{align*}
    \bigg\lvert &\int_\Omega (1 + y)^{2m + 2 k + 2} \partial_y^k \partial_x u \partial_y u \partial_y^{k+1} u dx dy \bigg\rvert \\
    &\lesssim \lVert (1 + y) \omega \rVert_{L^4} \lVert (1 + y)^{m + k} \partial^k_y \partial_x u \rVert_{L^4} \lVert (1 + y)^{m + k + 1} \partial_y^{k+1} u \rVert_{L^2} \\
    &\lesssim \lVert u \rVert_{H^{2,m}} \lVert u \rVert_{H^{k+1,m}} (\lVert u \rVert_{H^{k+1,m}} + \lVert \partial_x u \rVert_{H^{k+1,m}} ).
    \end{align*}
\end{enumerate}
\end{proof}
\begin{remark}
We note that the computations in case 2.1 of the previous lemma we have used that $(1 + y)^{m + k + 1} \partial_y^{k+2} u \in L^2 (\Omega \times (0,T))$, as this regularity property is required to make sense of $(1 + y)^{m + k + 1} v \partial_y^{k + 2} u$. In the proof of the global well-posedness of the hydrostatic Navier-Stokes equations \eqref{hydrostaticnavierstokes1}-\eqref{hydrostaticnavierstokes2} in Theorem \ref{globalwellposednessresult} we will treat the highest order estimate with only vertical derivatives (i.e. $k + 1 = s$ and $\alpha_1 = 0$) separately, more specifically in the proof of Lemma \ref{higherorderestimatelemma} by means of a mollified energy estimate. 
\end{remark}
\section{The local existence of solutions to the hydrostatic Navier-Stokes equations} \label{localexistencesection}

\begin{theorem} \label{localwellposednessresult}
Let $m > 1$ and $s \geq 4$, and moreover let $u_0 \in H^{s,m} (\Omega)$. Then there exists a $T^* > 0$ such that the hydrostatic Navier-Stokes equations \eqref{hydrostaticnavierstokes1}-\eqref{hydrostaticnavierstokes2} possess a local-in-time strong solution on the time interval $[0,T^*]$ such that
\begin{equation}
u \in L^\infty ((0,T^*); H^{s,m} (\Omega)), \quad \partial_x u \in L^2 ((0,T^*); H^{s,m} (\Omega)).
\end{equation}
\end{theorem}
\begin{proof}
First, we observe that if we make an even/odd extension for $u$ and $v$ with respect to $y$, we can extend the domain $\Omega$ to $\tilde{\Omega} \coloneqq \mathbb{T} \times \mathbb{R}$. This symmetry is preserved by the hydrostatic Navier-Stokes equations (and the boundary condition \eqref{boundarycondition} is naturally satisfied). Therefore it is equivalent to consider the hydrostatic Navier-Stokes equations \eqref{hydrostaticnavierstokes1}-\eqref{hydrostaticnavierstokes2} with even/odd-symmetry on $\tilde{\Omega}$. 
	
Next, we implicitly extend the domain of the cutoff function $\chi_R$ defined in equation \eqref{cutofffunction} from $\Omega$ to $\tilde{\Omega}$ by defining
\begin{equation*}
\chi_R (y) \coloneqq \chi_R (\lvert y \rvert).
\end{equation*}
{\noindent \bf Setup of the approximation scheme:} Then we introduce the following approximate system (for some $R > 0$)
\begin{align}
&\partial_t u_R + \chi_R (u_R \partial_x u_R + v_R \partial_y u_R) - \mu \partial_{xx} u_R = 0, \label{approximatesystem1} \\
&\partial_x u_R + \partial_y v_R = 0, \quad u_R \lvert_{t = 0} = \chi_R u_0. \label{approximatesystem2}
\end{align}
where as before $u_R : \tilde{\Omega} \times [0,T] \rightarrow \mathbb{R}$ and $v_R : \tilde{\Omega} \times [0,T] \rightarrow \mathbb{R}$ are the horizontal and vertical velocities. Given a smooth solution of this system, using the fact that $\chi_R \equiv 0$ for $y \geq 2 R$, we can compute that
\begin{equation*}
\frac{1}{2} \frac{d}{d t} \int_{\mathbb{T}} \int_{\lvert y \rvert \geq 2 R} u_R^2 dy dx + \mu \int_{\mathbb{T}} \int_{\lvert y \rvert \geq 2 R} (\partial_x u_R)^2 dy dx = 0.
\end{equation*}
Therefore because $\chi_R u_0 \equiv 0$ if $\lvert y \rvert \geq 2 R$, we deduce that $u_R (x,y) \equiv 0$ if $\lvert y \rvert \geq 2 R$. Because $u_R (x,y) = 0$ if $\lvert y \rvert = 2R$, we can extend $u_R$ on $\mathbb{T} \times [-2R, 2R]$ as a periodic function with respect to $y$, which means it can be expanded in a basis of trigonometric polynomials on $\Omega_R \coloneqq \mathbb{T} \times (\mathbb{R} / (4 R \mathbb{Z})$ which we will label by $\{ \varphi_j \}_{j=1}^\infty$. 

We now define the operator $P_N$ as the $L^2$-orthogonal Galerkin projection onto $\Span \{\varphi_1, \ldots, \varphi_N \}$ We then introduce the following Galerkin system with the domain $\mathbb{T} \times (\mathbb{R} / (4 R \mathbb{Z})$
\begin{align}
&\partial_t u_{R,N} + P_N \big[ \chi_R (u_{R,N} \partial_x u_{R,N} + v_{R,N} \partial_y u_{R,N}) \big] - \mu \partial_{xx} u_{R,N} = 0, \label{galerkin1} \\
&\partial_x u_{R,N} + P_N \partial_y v_{R,N} = 0, \quad u_{R,N} \lvert_{t = 0} = P_N (\chi_R u_0^{\lambda_R}), \label{galerkin2}
\end{align}
where we have mollified the initial datum with mollification parameter $\lambda_R = R^{-1}$. By the Picard-Lindelöf theorem, we know that there exists a local-in-time strong solution for this system. \\
{\noindent \bf Energy estimates for the Galerkin system:} First we observe that
\begin{equation}
\lVert v_{R,N} \rVert_{H^k} \lesssim \lVert \partial_x u_{R,N} \rVert_{H^k},
\end{equation}
where the constant depends on $R$, but not on $N$. We let $s \geq 4$, we compute the (unweighted) $H^s$-estimate for the Galerkin system, which gives (by using that $H^s (\Omega)$ is an algebra for $s > 1$)
\begin{align*}
& \frac{1}{2} \frac{d}{d t} \lVert u_{R,N} \rVert_{H^s}^2 + \mu \lVert \partial_x u_{R,N} \rVert_{H^s}^2 \\
&\lesssim \lVert u_{R,N} \rVert_{H^s}^2 \lVert \partial_x u_{R,N} \rVert_{H^s} + \sum_{\beta \leq \alpha, \lvert \beta \rvert \geq 1} \int_\Omega \partial^\beta v_{N,R} \partial^{\alpha - \beta} \partial_y u_{N,R} \partial^\alpha u_{N,R} dx dy \\
&+ \frac{1}{2} \int_{\Omega_R} \chi_R  v_{R,N} \partial_y ( (\partial^\alpha u_{R,N})^2) dx dy \\
&\lesssim \lVert u_{R,N} \rVert_{H^s}^2 \lVert \partial_x u_{R,N} \rVert_{H^s} + \lVert u_{R,N} \rVert_{H^s}^2 \lVert \partial_x u_{R,N} \rVert_{H^s} - \frac{1}{2} \int_{\Omega_R} \chi_R' v_{R,N} (\partial^\alpha u_{R,N})^2 dx dy \\
&+ \frac{1}{2} \int_\Omega \chi_R \partial_x u_{R,N} (\partial^\alpha u_{R,N})^2 dx dy \\
&\lesssim \frac{\mu}{2} \lVert \partial_x u_{R,N} \rVert_{H^s}^2 + \lVert u_{R,N} \rVert_{H^s}^4 + 1,
\end{align*}
where we have used the Sobolev embedding theorem. We notice that this estimate gives a bound on the $H^s$-norm of $u_{R,N}$ which is independent of $N$ (but dependent on $R$). Using equation \eqref{galerkin1}, we then conclude that
\begin{equation*}
\lVert u_{R,N} \rVert_{L^\infty ((0,T);H^s (\Omega))} + \lVert \partial_t u_{R,N} \rVert_{L^2 ((0,T); H^{s-1} (\Omega))} \leq K < \infty,
\end{equation*}
where the constant $K$ depends on $R$ but is independent of $N$. Now by using the Aubin-Lions lemma we have as $N \rightarrow \infty$
\begin{align}
u_{R,N} &\overset{\ast}{\rightharpoonup} u_R \quad \text{ in } \quad L^\infty ((0,T); H^s (\Omega)), \\
u_{R,N} &\rightarrow u_R \quad \text{ in } \quad C([0,T]; H^{s-1} (\Omega)), \\
\partial_x u_{R,N} &\rightharpoonup \partial_x u_R \quad \text{ in } \quad L^2 ((0,T); H^s (\Omega)),
\end{align}
where $u_R \in C_w ([0,T]; H^s (\Omega))$ and $\partial_x u_R \in L^2 ((0,T); H^s (\Omega))$. The function $u_R$ is a solution of system \eqref{approximatesystem1}-\eqref{approximatesystem2}. One can also deduce that $v_{R,N} \rightarrow v_R$ in $C([0,T]; H^{s-2} (\Omega))$. We now seek to establish estimates which are uniform in $R$. Recall that we have mollified the initial data which means that the solution $u_R$ is in fact smooth (as one can obtain the higher order uniform-in-$N$ estimates in a similar manner as before). We first notice that by using the same ideas as in the proofs of Lemmas \ref{horizontaladvectionlemma} and \ref{verticaladvectionlemma}, we have for $\lvert \alpha \rvert \leq s$
\begin{align}
&\bigg\lvert \int_\Omega (1 + y)^{2 m + 2 \alpha} \partial^\alpha (\chi_R u_R \partial_x u_R) \cdot \partial^\alpha u_R dx dy \bigg\rvert \lesssim \frac{\mu}{4} \lVert (1 + y)^{m + \alpha_2} \partial^\alpha \partial_x u_R \rVert_{L^2}^2 \nonumber \\
&+ \big(\lVert u_R \rVert_{H^{k,m}}^2 + \lVert \partial_x u_R \rVert_{L^\infty}^2 + \lVert (1 + y)^2 \partial_y^2 \partial_x u_R \rVert_{L^2}^2 + \lVert \partial_x u_R \rVert_{H^{2,m}}^2 + 1 \big) \lVert u_R \rVert_{H^{k+1,m}}^2,
\end{align}
as well as 
\begin{align}
\bigg\lvert &\int_\Omega (1 + y)^{2 m + 2 \alpha} \partial^\alpha (\chi_R v_R \partial_y u_R) \cdot \partial^\alpha u_R dx dy \bigg\rvert \lesssim \frac{\mu}{4} \lVert (1 + y)^{m + \alpha_2} \partial^\alpha \partial_x u \rVert_{L^2}^2 \nonumber \\
&+ \big(\lVert u_R \rVert_{H^{k,m}}^2 + \lVert \partial_x u_R \rVert_{H^{k,m}}^2 + \lVert u_R \rVert_{H^{2,m}}^4 + \lVert v_R \rVert_{L^\infty} + 1 \big) \lVert u_R \rVert_{H^{k+1,m}}^2.
\end{align}
Note that in these estimates we have omitted the norms of $\chi_R$, as any derivative of $\chi_R$ will lead to at least one factor of $R^{-1}$ and can hence be bounded by using the same norms of $u_R$ and $v_R$ on the right-hand side of these estimates (where the constant might depend on $\lVert \chi \rVert_{C^s}$, but not on $R$), so that these contributions will go to zero as $R \rightarrow \infty$. 

By using these bounds on the advection terms, we compute the $H^{s,m}$-estimate (for $s \geq 4$ and $m > 1$) for equations \eqref{approximatesystem1}-\eqref{approximatesystem2}, which gives
\begin{align*}
\frac{d}{d t} \lVert u_R \rVert_{H^{s,m}}^2 + \mu \lVert \partial_x u_R \rVert_{H^{s,m}}^2 &\lesssim \big(\lVert u_R \rVert_{H^{s-1,m}}^2 + \lVert \partial_x u_R \rVert_{H^{s-1,m}}^2 + \lVert u_R \rVert_{H^{s-1,m}}^4 + \lVert v_R \rVert_{L^\infty} + 1 \big) \lVert u_R \rVert_{H^{s,m}}^2 \\
&\lesssim \lVert u_R \rVert_{H^{s,m}}^6 + 1,
\end{align*}
where we have used Lemma \ref{vboundlemma}. We notice that the constants in this estimate are independent of $R$. Therefore, by Lemma 6.2 in \cite{masmoudi2015}, Lemma \ref{compactnesslemma} as well as the Aubin-Lions lemma, we know that there exists a subsequence as $R \rightarrow \infty$ such that (because $\partial_t u_R \in L^2 ((0,T); H^{s-1,m-1} (\Omega))$ with a bound which is uniform in $R$)
\begin{align}
u_R &\overset{\ast}{\rightharpoonup} u \quad \text{ in } \quad L^\infty ((0,T); H^{s,m} (\Omega)), \\
u_R &\rightarrow u \quad \text{ in } \quad C([0,T]; H^{s-1,m-1} (\Omega)), \\
\partial_x u_R &\rightharpoonup \partial_x u \quad \text{ in } \quad L^2 ((0,T); H^{s,m} (\Omega)),
\end{align}
where $u \in L^\infty ((0,T); H^{s,m} (\Omega))$ and $\partial_x u \in L^2 ((0,T); H^{s,m} (\Omega))$. \\
{\noindent \bf Proof of uniqueness of the solution:} Finally, we show the uniqueness of the strong solution. Suppose there exist two strong solutions $(u_1, v_1)$ and $(u_2, v_2)$ with a mutual interval of existence $[0, T^{**}]$ such that $u_1, u_2 \in L^\infty ((0,T); H^{s,m} (\Omega)), \partial_x u_1, \partial_x u_2 \in L^2 ((0,T); H^{s,m} (\Omega))$, which have the same initial data $u_0$. Then we will denote the difference between these two solutions by
\begin{equation}
\delta u \coloneqq u_1 - u_2, \quad \delta v = v_1 - v_2.
\end{equation}
We note that the difference satisfies the following equation
\begin{align*}
&\partial_t (\delta u) + u_1 \partial_x (\delta u) + v_1 \partial_y (\delta u) + \delta u \partial_x u_2 + \delta v \partial_y u_2 - \mu \partial_{xx} (\delta u) = 0.
\end{align*}
One can check that $\partial_t u \in L^2 ((0,T); H^{s-1,m-1} (\Omega))$, then by taking the $L^2$ inner product with $\delta u$ gives that
\begin{align*}
\frac{1}{2} \frac{d}{d t} \lVert \delta u \rVert_{L^2}^2 + \mu \lVert \partial_x \delta u \rVert_{L^2}^2 &\lesssim \lVert \delta u \rVert_{L^2}^2 \lVert \partial_x u_2 \rVert_{L^\infty} + \bigg\lVert \frac{\delta v}{1 + y} \bigg\rVert_{L^2} \lVert (1 + y) \partial_y u_2 \rVert_{L^\infty} \lVert \delta u \rVert_{L^2} \\
&\lesssim \lVert \delta u \rVert_{L^2}^2 \lVert \partial_x u_2 \rVert_{L^\infty} + \lVert \partial_x \delta u \rVert_{L^2} \lVert (1 + y) \partial_y u_2 \rVert_{L^\infty} \lVert \delta u \rVert_{L^2} \\
&\lesssim \lVert \delta u \rVert_{L^2}^2 \lVert \partial_x u_2 \rVert_{L^\infty} + \frac{\mu}{2} \lVert \partial_x \delta u \rVert_{L^2}^2 + \frac{1}{2 \mu} \lVert (1 + y) \partial_y u_2 \rVert_{L^\infty}^2 \lVert \delta u \rVert_{L^2}^2
\end{align*}
where we have used Lemma \ref{hardylemma}. The uniqueness of solutions then follows from the Gronwall inequality. Note that in the derivation of this estimate we have integrated by parts, which is fine as $v (\delta u)^2 \in L^1 (\Omega \times (0,T))$, which is sufficient for the boundary terms to vanish. The integration by parts can be justified by performing the energy estimate with a cutoff function $\chi_R$ and then sending $R \rightarrow \infty$.
\end{proof}
\begin{remark}
Another approach to prove the local existence of strong solutions for the hydrostatic Navier-Stokes equations \eqref{hydrostaticnavierstokes1}-\eqref{hydrostaticnavierstokes2} would be to consider the linearised version of the approximate system \eqref{approximatesystem1}-\eqref{approximatesystem2}. In other words, given an approximate solution $(u^n_R, v^n_R)$, one would compute the next iteration $(u^{n+1}_R, v^{n+1}_R)$ by means of the following system
\begin{align*}
&\partial_t u_R^{n+1} + \chi_R (u_R^n \partial_x u_R^n + v_R^n \partial_y u_R^n) - \mu \partial_{xx} u_R^{n+1} = 0, \\
&\partial_x u_R^{n+1} + \partial_y v_R^{n+1} = 0, \quad u_R \lvert_{t = 0} = \chi_R u_0. 
\end{align*}
This system is an inhomogeneous anisotropic heat equation, so given $(u^n_R, v^n_R)$ one can solve it by means of the Fourier transform (with respect to $x$). One can start the iteration by taking $u^0_R = \chi_R u_0$. The existence of solutions for the approximate system \eqref{approximatesystem1}-\eqref{approximatesystem2} (i.e. for a fixed $R > 0$) can then be proved by means of a fixed point argument. The rest of the local existence proof (i.e. the handling of the limit $R \rightarrow \infty$) then proceeds in a similar fashion. This approach is more similar to what is done in the work \cite{masmoudi2015}.
\end{remark}

\section{The global existence of solutions to the hydrostatic Navier-Stokes equations} \label{globalexistencesolution}
\subsection{Statement of the main result and structure of the proof}
\begin{theorem} \label{globalwellposednessresult}
Let $m > 1$ and $s \geq 4$, and let $u \in L^\infty ((0,T^*); H^{s,m} (\Omega))$ be a strong solution of the hydrostatic Navier-Stokes equations \eqref{hydrostaticnavierstokes1}-\eqref{hydrostaticnavierstokes2} for some time interval $[0,T^*)$ and an initial datum $u_0 \in H^{s,m} (\Omega)$ such that $\partial_x u \in L^2 ((0,T^*); H^{s,m} (\Omega))$. Then the solution $u$ is in fact global and has the following regularity (for any $T > 0$)
\begin{equation}
u \in L^\infty ((0,T); H^{s,m} (\Omega)), \quad \partial_x u \in L^2 ((0,T); H^{s,m} (\Omega)).
\end{equation}
\end{theorem}
The proof of this lemma is split into three lemmas. In Lemma \ref{conservationlawslemma} we establish the unweighted $L^2$- and $L^\infty$-estimates for $u$ and $\omega$, and the weighted $L^2$-estimates for $u$, which are all global-in-time and rely on the energy balances for the hydrostatic Navier-Stokes equations. In Lemma \ref{H2mestimatelemma} we prove the global-in-time $H^{2,m}$-estimate for $u$. In Lemma \ref{higherorderestimatelemma} we then prove the higher order energy estimates. The highest order energy estimate for $\partial^s_y u$ will be treated separately by a mollification argument, as the time derivative $\partial_t \partial_y^s u$ lacks sufficient regularity for the energy estimate to be computed directly.
\begin{lemma} \label{conservationlawslemma}
Let $u \in L^\infty ((0,T^*); H^{s,m} (\Omega))$ be a local solution of the hydrostatic Navier-Stokes equations (as constructed in Theorem \ref{localwellposednessresult}) with $m > 1$ and $s \geq 4$ such that $\partial_x u \in L^2 ((0,T^*); H^{s,m} (\Omega))$. Then the following a priori estimates hold for all $T < T^*$
\begin{align}
\lVert u \rVert_{L^2}^2 + \mu \int_0^T \lVert \partial_x u \rVert_{L^2}^2 dt &\lesssim \lVert u_0 \rVert_{L^2}^2, \\
\lVert u \rVert_{L^\infty} &\lesssim \lVert u_0 \rVert_{L^\infty}, \\
\lVert \omega \rVert_{L^2} + \mu \int_0^T \lVert \partial_x \omega \rVert_{L^2}^2 dt &\lesssim \lVert \omega_0 \rVert_{L^2}^2, \\
\lVert \omega \rVert_{L^\infty} &\lesssim \lVert \omega_0 \rVert_{L^\infty}, \\
\lVert (1 + y)^m u \rVert_{L^2}^2 + \mu \int_0^T \lVert (1 + y)^m \partial_x u \rVert_{L^2}^2 &\lesssim \exp \bigg( \frac{1}{2 \mu} \lVert u_0 \rVert_{L^\infty}^2 T \bigg) \lVert (1 + y)^m u_0 \rVert_{L^2}^2,
\end{align}
where the constants are uniform on $[0, T^*)$. In other words, the solution $u$ preserves the following regularity (uniformly for any $T < T^*$)
\begin{equation} \label{regularityassumptions}
u \in L^\infty ((0,T); L^\infty (\Omega)), \quad v \in L^2 (\Omega \times (0,T)), \quad \omega \in L^\infty ((0,T); L^\infty (\Omega)),
\end{equation}
which means that these norms are uniformly bounded on $[0, T^*)$.
\end{lemma}
\begin{lemma} \label{H2mestimatelemma}
Let $m > 1$, $s \geq 4$ and $T^* > 0$. We assume that $u \in L^\infty ((0,T^*); H^{s,m} (\Omega))$ be a local strong solution of the hydrostatic Navier-Stokes equations \eqref{hydrostaticnavierstokes1}-\eqref{hydrostaticnavierstokes2} such that $\partial_x u \in L^2 ((0,T^*); H^{s,m} (\Omega))$ then the following regularity bounds hold uniformly on the time interval $[0, T^*)$
\begin{equation}
\lVert u \rVert_{L^\infty ((0,T); H^{2,m} (\Omega))} + \lVert \partial_x u \rVert_{L^2 ((0,T); H^{2,m} (\Omega))} + \lVert v \rVert_{L^\infty ((0,T); L^\infty (\Omega))} \leq K,
\end{equation}
where the constant $K$ is uniformly bounded for any $T < T^*$.
\end{lemma}
\begin{lemma} \label{higherorderestimatelemma}
Let $m > 1 $, $s \geq 4$ and $T^* > 0$, and let $u$ be the local-in-time strong solution of the hydrostatic Navier-Stokes equations \eqref{hydrostaticnavierstokes1}-\eqref{hydrostaticnavierstokes2} from Theorem \ref{localwellposednessresult} such that $u \in L^\infty ((0,T^*); H^{s,m} (\Omega))$ and $\partial_x u \in L^2 ((0,T^*); H^{s,m} (\Omega))$. Then for $k \geq 2$ the following a priori estimate holds
\begin{align*}
\frac{d}{d t} \lVert u \rVert_{H^{k+1,m}}^2 + \mu \lVert \partial_x u \rVert_{H^{k+1,m}}^2 &\lesssim \big(\lVert u \rVert_{H^{k,m}}^2 + \lVert \partial_x u \rVert_{H^{k,m}}^2 + \lVert u \rVert_{H^{2,m}}^4 + \lVert v \rVert_{L^\infty} + 1 \big) \lVert u \rVert_{H^{k+1,m}}^2.
\end{align*} 
\end{lemma}
Next we proceed to give the proof of Theorem \ref{globalwellposednessresult} using Lemmas \ref{conservationlawslemma}-\ref{higherorderestimatelemma}. 
\begin{proof}[Proof of Theorem \ref{globalwellposednessresult}]
By Theorem \ref{localwellposednessresult} we know that under the assumptions of Theorem \ref{globalwellposednessresult} the hydrostatic Navier-Stokes equations possess a local-in-time strong solution, which is unique on its interval of existence. By Lemma \ref{conservationlawslemma}, it follows that the $L^2$- and $L^\infty$-norms of the velocity and vorticity remain bounded. Moreover, the weighted $L^2$-norm for $u$ is also bounded. Then from Lemma \ref{H2mestimatelemma} it follows that $u \in L^\infty ((0,T); H^{2,m} (\Omega))$, $\partial_x u \in L^2 ((0,T); H^{2,m} (\Omega))$ and $v \in L^\infty ((0,T); L^\infty (\Omega))$ uniformly on any finite time interval on which the solution $u$ exists. Finally, the global-in-time higher order regularity estimates of the solution follow from Lemma \ref{higherorderestimatelemma}, which then proves the global well-posedness. 
\end{proof}
\subsection{Proof of the energy and vorticity bounds}
\begin{proof}[Proof of Lemma \ref{conservationlawslemma}]
We first prove the $L^2$- and $L^\infty$-estimates for the velocity. On the interval of existence, we know that $v \in L^2 (\Omega \times (0,T))$ and $u \in L^\infty ((0,T); L^\infty (\Omega))$.
We then take the action of equation \eqref{hydrostaticnavierstokes1} with $p \chi_R u \lvert u \rvert^{p-2} \in L^\infty ((0,T); L^\infty (\Omega))$ (while $\partial_t u \in L^2 ((0,T); H^{s-1,m-1} (\Omega))$), which gives
\begin{align}
\frac{d}{d t} \lVert \chi_R^{1/p} u \rVert_{L^p}^p &+ \mu p (p-1) \int_{\Omega} \chi_R \big[ \lvert u \rvert^{p-2} \lvert \partial_x u \rvert^2 \big] dx dy = - \int_{\Omega} \chi_R \big[ \partial_x (u \lvert u \rvert^p ) + \partial_y (v \lvert u \rvert^p)  \big] dx dy \nonumber \\
&= \int_\Omega \chi_R' v \lvert u \rvert^p dx dy, \label{Lpestimate}
\end{align}
where we have used the incompressibility condition, the periodicity in $x$ and the compact support of $\chi_R$. Then by the assumed regularity we know that $v \lvert u \rvert^p \in L^1 (\Omega \times (0,T))$. Moreover, we observe that $\chi_R' (x) = \frac{1}{R} \chi' (y/R)$. Therefore we have
\begin{equation*}
\int_\Omega \chi_R' v \lvert u \rvert^p dx dy \leq \frac{1}{R} \int_\Omega \lvert u \rvert^p \lvert v \rvert dx dy \xrightarrow[]{R \rightarrow \infty} 0.
\end{equation*}
Therefore, from estimate \eqref{Lpestimate} we deduce that on the interval of existence of the strong solution $u$, we have
\begin{equation*}
\lVert u \rVert_{L^p} \leq \lVert u_0 \rVert_{L^p}. 
\end{equation*}
Then by taking the limit $p \rightarrow \infty$ and using Theorem 2.8 in \cite{adams} (by applying it to the bounded subdomains $\Omega_R = \mathbb{T} \times [0, R]$ for any $R > 0$), we find
\begin{equation} \label{velocityLinftyestimate}
\lVert u \rVert_{L^\infty} \leq \lVert u_0 \rVert_{L^\infty}, 
\end{equation}
where we have used that $u_0 \in L^2 (\Omega) \cap L^\infty (\Omega)$. It is important to observe that estimate \eqref{Lpestimate} does not depend on the norm $\lVert v \rVert_{L^2}$ (after we have sent $R \rightarrow \infty$). \\
{\noindent \bf Unweighted $L^2$- and $L^\infty$-estimates for the vorticity:} Now we perform a similar estimate for the vorticity $\omega$, we take the action of equation \eqref{vorticityequation} with $p \chi_R \omega \lvert \omega \rvert^{p-2} \in L^\infty ((0,T); L^\infty (\Omega))$, this then gives
\begin{align}
\frac{d}{d t} \lVert \chi_R^{1/p} \omega \rVert_{L^p}^p &+ \mu p (p-1) \int_{\Omega} \chi_R \big[ \lvert \omega \rvert^{p-2} \lvert \partial_x \omega \rvert^2 \big] dx dy = - \int_{\Omega} \chi_R \big[ \partial_x (u \lvert \omega \rvert^p ) + \partial_y (v \lvert \omega \rvert^p)  \big] dx dy \nonumber \\
&= \int_\Omega \chi_R' v \lvert \omega \rvert^p dx dy. \label{Lpestimatevorticity}
\end{align}
Under the assumption that $v \in L^2 (\Omega \times (0,T))$ and $\omega \in L^\infty ((0,T); L^\infty (\Omega))$ then as before one can show that
\begin{equation*}
\int_\Omega \chi_R' v \lvert \omega \rvert^p dx dy \leq \frac{1}{R} \int_\Omega \lvert \omega \rvert^p \lvert v \rvert dx dy \xrightarrow[]{R \rightarrow \infty} 0.
\end{equation*}
Then we deduce the following two estimates (for $p \in [2, \infty)$)
\begin{align}
\lVert \omega \rVert_{L^p} &\leq \lVert \omega_0 \rVert_{L^p}, \\
\lVert \omega \rVert_{L^\infty} &\leq \lVert \omega_0 \rVert_{L^\infty}. \label{vorticityLinftyestimate}
\end{align}
We can also conclude that
\begin{equation*}
\partial_x u, \partial_{xy} u \in L^2 (\Omega \times (0,T)).
\end{equation*}

{\noindent \bf Weighted $L^2$-estimate for $u$:} We take the duality bracket of equation \eqref{hydrostaticnavierstokes1} with $\chi_R (1 + y)^{2m} u$ which gives
\begin{align}
\frac{d}{d t} \lVert \chi_R^{1/2} (1 + y)^m u \rVert_{L^2}^2 &+ 2 \mu \lVert \chi_R^{1/2} (1 + y)^m \partial_x u \rVert_{L^2}^2 = - \int_{\Omega} \chi_R (1 + y)^{2m} \big[ \partial_x (u \lvert u \rvert^2 ) + \partial_y (v \lvert u \rvert^2)  \big] dx dy \nonumber \\
&= 2m \int_\Omega \chi_R (1 + y)^{2m-1} v \lvert u \rvert^2 dx dy + \int_\Omega \chi_R' (1+y)^{2m} v \lvert u \rvert^2 dx dy.
\end{align}
The first term on the right-hand side is estimated as follows
\begin{align*}
\bigg\lvert \int_\Omega \chi_R (1 + y)^{2m-1} v \lvert u \rvert^2 dx dy \bigg\rvert &\leq \lVert (1 + y)^m u \rVert_{L^2} \lVert (1 + y)^{m-1} v \rVert_{L^2} \lVert u \rVert_{L^\infty} \\
&\lesssim \lVert (1 + y)^m u \rVert_{L^2} \lVert (1 + y)^m \partial_x u \rVert_{L^2} \lVert u_0 \rVert_{L^\infty},
\end{align*}
where we have used Lemma \ref{hardylemma} and estimate \eqref{velocityLinftyestimate}. By using the definition of $\chi_R$, the second term can be estimated as follows
\begin{equation*}
\int_\Omega \chi_R' (1+y)^{2m} v \lvert u \rvert^2 dx dy = \int_{\mathbb{T}} \int_R^{2R} \chi \big( y/ R \big) \frac{(1+y)^{2m}}{R} v \lvert u \rvert^2 dx dy.
\end{equation*}
We then have
\begin{align*}
\bigg\lvert \int_{\mathbb{T}} \int_R^{2R} \chi \big( y/ R \big) \frac{(1+y)^{2m}}{R} v \lvert u \rvert^2 dx dy \bigg\rvert &\leq 3 \int_{\mathbb{T}} \int_R^{2R} (1+y)^{2m-1} \lvert v \rvert u^2 dx dy \xrightarrow[]{R \rightarrow \infty} 0,
\end{align*}
where we used that on the support of $\chi_R$ we have $1 + y \leq 3 R$.
The convergence to zero of the integral follows from the dominated convergence theorem, as by Lemma \ref{hardylemma} and estimate \eqref{velocityLinftyestimate} we deduce that $(1+y)^{2m-1} \lvert v \rvert u^2 \in L^1 (\Omega \times (0,T))$.
Therefore we obtain the following weighted $L^2$-estimate (by sending $R \rightarrow \infty$)
\begin{align}
\frac{d}{d t} \lVert (1 + y)^m u \rVert_{L^2}^2 &+ 2 \mu \lVert (1 + y)^m \partial_x u \rVert_{L^2}^2 \lesssim \lVert (1 + y)^m u \rVert_{L^2} \lVert (1 + y)^{m-1} v \rVert_{L^2} \lVert u \rVert_{L^\infty} \nonumber \\
&\lesssim \lVert (1 + y)^m u \rVert_{L^2} \lVert (1 + y)^m \partial_x u \rVert_{L^2} \lVert u \rVert_{L^\infty} \nonumber \\
&\lesssim \frac{1}{2 \mu} \lVert u_0 \rVert_{L^\infty}^2 \lVert (1 + y)^m u \rVert_{L^2}^2 + \frac{\mu}{2} \lVert (1 + y)^m \partial_x u \rVert_{L^2}^2. \label{weightedL2estimate}
\end{align}
This completes the proof of the lemma.
\end{proof}
\subsection{Proof of the $H^{2,m}$-estimate}
\begin{proof}[Proof of Lemma \ref{H2mestimatelemma}]
We first establish the unweighted $L^2$-estimate of $\partial_x u$, taking the $L^2 (\Omega)$-inner product of equation \eqref{hydrostaticnavierstokes1} with $-\chi_R \partial_{xx} u$ gives
\begin{align*}
\frac{1}{2} \frac{d}{d t} \lVert \chi_R^{1/2} \partial_x u \rVert_{L^2}^2 &+ \mu \lVert \chi_R^{1/2} \partial_{xx} u \rVert_{L^2}^2 = - \int_\Omega \big[ u \partial_x u + v \partial_y u \big] \chi_R \partial_{xx} u dx dy \\
&\lesssim \lVert u \rVert_{L^\infty} \lVert \partial_x u \rVert_{L^2} \lVert \partial_{xx} u \rVert_{L^2} + \lVert v \rVert_{L^2} \lVert \partial_y u \rVert_{L^\infty} \lVert \partial_{xx} u \rVert_{L^2} \\
&\lesssim \frac{1}{\mu} \lVert u_0 \rVert_{L^\infty}^2 \lVert \partial_x u \rVert_{L^2}^2 + \frac{\mu}{4} \lVert \partial_{xx} u \rVert_{L^2}^2 + \frac{1}{\mu} \lVert (1 + y) \partial_x u \rVert_{L^2}^2 \lVert \omega_0 \rVert_{L^\infty}^2 + \frac{\mu}{4} \lVert \partial_{xx} u \rVert_{L^2}^2
\end{align*}
where we have used estimates \eqref{velocityLinftyestimate} and \eqref{vorticityLinftyestimate}, as well as Lemma \ref{hardylemma}. Then by estimate \eqref{weightedL2estimate} it follows that $\frac{1}{\mu} \lVert (1 + y) \partial_x u \rVert_{L^2}^2 \lVert \omega_0 \rVert_{L^\infty}^2 \in L^1 (0,T)$. Then by sending $R \rightarrow \infty$ and applying the Gronwall inequality in this bound, we find that $\partial_x u \in L^\infty ((0,T); L^2 (\Omega))$ and $\partial_{xx} u \in L^2 (\Omega \times (0,T))$. Therefore, by applying Lemma \ref{vboundlemma}, we obtain that $v \in L^2 ((0,T); L^\infty (\Omega))$ together with the following estimate
\begin{equation} \label{vboundproof}
\lVert v \rVert_{L^\infty (\Omega)} \lesssim \lVert (1 + y)^m \partial_x u \rVert_{L^2 (\Omega)}^{1/2} \lVert \partial_{xx} u \rVert_{L^2 (\Omega)}^{1/2}.
\end{equation}
{\noindent \bf Weighted $L^2$-estimate for the vorticity:} Now we take the $L^2$-action of the vorticity equation \eqref{vorticityequation} with $(1 + y)^{2m+2} \omega \chi_R$, which gives
\begin{align}
	\frac{d}{d t} \lVert \chi_R^{1/2} (1 + y)^{m+1} &\omega \rVert_{L^2}^2 + 2 \mu \lVert \chi_R^{1/2} (1 + y)^{m+1} \partial_x \omega \rVert_{L^2}^2 \nonumber \\
    &= - \int_{\Omega} \chi_R (1 + y)^{2m+2} \big[ \partial_x (u \lvert \omega \rvert^2 ) + \partial_y (v \lvert \omega \rvert^2)  \big] dx dy \nonumber \\
	&= (2m + 2) \int_\Omega \chi_R (1 + y)^{2m+1} v \lvert \omega \rvert^2 dx dy + \int_\Omega \chi_R' (1+y)^{2m+2} v \lvert \omega \rvert^2 dx dy. 
\end{align}
We then estimate the first term on the right-hand side in the following way
\begin{align*}
\bigg\lvert \int_\Omega \chi_R (1 + y)^{2m+1} v \lvert \omega \rvert^2 dx dy \bigg\rvert &\lesssim \lVert v \rVert_{L^\infty} \lVert (1 + y)^{m+1} \omega \rVert_{L^2}^2.
\end{align*}
Because we have $(1+y)^{2m+2} v \lvert \omega \rvert^2 \in L^1 (\Omega)$ on $[0, T^*)$, it follows from the dominated convergence theorem that
\begin{equation*}
\int_\Omega \chi_R' (1+y)^{2m+2} v \lvert \omega \rvert^2 dx dy \xrightarrow[]{R \rightarrow \infty} 0.
\end{equation*}
Therefore we end up with the following bound
\begin{equation}
\frac{d}{d t} \lVert \chi_R^{1/2} (1 + y)^{m+1} \omega \rVert_{L^2}^2 + 2 \mu \lVert \chi_R^{1/2} (1 + y)^{m+1} \partial_x \omega \rVert_{L^2}^2 \lesssim \lVert v \rVert_{L^\infty} \lVert (1 + y)^{m+1} \omega \rVert_{L^2}^2. \label{weightedL2estimatevorticity}
\end{equation}
Therefore we have $(1 + y)^{m+1} \omega \in L^\infty ((0,T); L^2 (\Omega))$ and $(1 + y)^{m+1} \partial_x \omega \in L^2 (\Omega \times (0,T))$. \\
{\noindent \bf Weighted $L^2$-estimate for $\partial_x u$:} Now we take the action of equation \eqref{hydrostaticnavierstokes1} with $-\chi_R (1 + y)^{2m} \partial_{xx} u$, which gives
\begin{align}
	\frac{1}{2} \frac{d}{d t} &\lVert \chi_R^{1/2} (1 + y)^m \partial_x u \rVert_{L^2}^2 + \mu \lVert \chi_R^{1/2} (1 + y)^m \partial_{xx} u \rVert_{L^2} = \int_\Omega (1 + y)^{2m} \chi_R \partial_{xx} u \big[ u \partial_x u + v \partial_y u \big] dx dy \nonumber \\
    &\lesssim \lVert u \rVert_{L^\infty} \lVert (1 + y)^m \partial_x u \rVert_{L^2} \lVert (1 + y)^m \partial_{xx} u \rVert_{L^2} + \lVert v \rVert_{L^\infty} \lVert (1 + y)^m \partial_{xx} u \rVert_{L^2} \lVert (1 + y)^m \omega \rVert_{L^2} \nonumber \\
    &\lesssim \frac{1}{\mu} \lVert u_0 \rVert_{L^\infty}^2 \lVert (1 + y)^m \partial_x u \rVert_{L^2}^2 + \frac{\mu}{2} \lVert (1 + y)^m \partial_{xx} u \rVert_{L^2}^2 + \frac{1}{\mu} \lVert v \rVert_{L^\infty}^2 \lVert (1 + y)^m \omega \rVert_{L^2}^2,
\end{align}
where we have used estimates \eqref{velocityLinftyestimate}, \eqref{vorticityLinftyestimate}, \eqref{vboundproof} and \eqref{weightedL2estimatevorticity}. \\
{\noindent \bf Weighted $L^2$-estimate for $\partial_{xx} u$:} Taking the $x$-derivative of equation \eqref{hydrostaticnavierstokes1} gives that
\begin{equation*}
\partial_t \partial_x u - \mu \partial_x^3 u + (\partial_x u)^2 + \partial_x v \partial_y u + u \partial_x^2 u + v \partial_{xy} u = 0.
\end{equation*}
Taking the $L^2 (\Omega)$-inner product with $- (1 + y)^{2m} \partial_{xxx} u$ gives that
\begin{align}
	\frac{1}{2} \frac{d}{d t} &\lVert (1 + y)^m \partial_{xx} u \rVert_{L^2}^2 + \mu \lVert (1 + y)^m \partial_x^3 u \rVert_{L^2}^2 \nonumber \\
    &= \int_\Omega (1 + y)^{2m} \partial_x^3 u \big[ (\partial_x u)^2 + \partial_x v \partial_y u + u \partial_x^2 u + v \partial_{xy} u \big] dx dy \nonumber \\
    &\lesssim \lVert (1 + y)^m \partial_x^3 u \rVert_{L^2} \lVert (1 + y)^{m/2} \partial_x u \rVert_{L^4}^2 + \lVert \partial_x v \rVert_{L^\infty} \lVert (1 + y)^m \omega \rVert_{L^\infty} \lVert (1 + y)^m \partial_x^3 u \rVert_{L^2} \nonumber \\
    &+ \lVert u \rVert_{L^\infty} \lVert (1 + y)^m \partial_x^2 u \rVert_{L^2} \lVert (1 + y)^m \partial_x^3 u \rVert_{L^2} + \lVert v \rVert_{L^\infty} \lVert (1 + y)^m \partial_{xy} u \rVert_{L^2} \lVert (1 + y)^m \partial_x^3 u \rVert_{L^2}. \nonumber
\end{align}
By the Ladyzhenskaya inequality we have
\begin{align}
\lVert (1 + y)^{m/2} \partial_x u \rVert_{L^4}^2 &\lesssim \lVert (1 + y)^{m/2} \partial_x u \rVert_{L^2}^2 + \lVert (1 + y)^{m/2} \partial_x u \rVert_{L^2} \lVert \nabla ((1 + y)^{m/2} \partial_x u) \rVert_{L^2} \nonumber \\
&\lesssim \lVert (1 + y)^m \partial_x u \rVert_{L^2}^2 + \lVert (1 + y)^m \partial_x u \rVert_{L^2} \lVert (1 + y)^m \partial_{xx} u \rVert_{L^2} \nonumber \\
&+ \lVert (1 + y)^m \partial_x u \rVert_{L^2} \lVert (1 + y)^m \partial_{xy} u \rVert_{L^2}. \label{ladyzhenskayainequality}
\end{align}
Therefore we can conclude that
\begin{align*}
&\frac{1}{2} \frac{d}{d t} \lVert (1 + y)^m \partial_{xx} u \rVert_{L^2}^2 + \mu \lVert (1 + y)^m \partial_x^3 u \rVert_{L^2}^2 \\
&\lesssim \lVert u_0 \rVert_{L^\infty}^2 \lVert (1 + y)^m \partial_x^2 u \rVert_{L^2}^2 + \lVert v \rVert_{L^\infty}^2 \lVert (1 + y)^m \partial_{xy} u \rVert_{L^2}^2 + \lVert (1 + y)^m \partial_x u \rVert_{L^2}^4 \\
&+ \lVert (1 + y)^m \partial_x u \rVert_{L^2}^2 \lVert (1 + y)^m \partial_x \nabla u \rVert_{L^2}^2 + \lVert (1 + y)^m \partial_{xx} u \rVert_{L^2}^{1/2} \lVert (1 + y)^m \partial_x^3 u \rVert_{L^2}^{3/2} \lVert (1 + y)^m \omega \rVert_{L^2} \\
&\lesssim \lVert u_0 \rVert_{L^\infty}^2 \lVert (1 + y)^m \partial_x^2 u \rVert_{L^2}^2 + \lVert (1 + y)^m \partial_x u \rVert_{L^2} \lVert (1 + y)^m \partial_{xx} u \rVert_{L^2} \lVert (1 + y)^m \partial_{xy} u \rVert_{L^2}^2 + \frac{\mu}{2} \lVert (1 + y)^m \partial_x^3 u \rVert_{L^2}^2 \\
&+ \lVert (1 + y)^m \partial_x u \rVert_{L^2}^4 + \lVert (1 + y)^m \partial_x u \rVert_{L^2}^2 \lVert (1 + y)^m \partial_x \nabla u \rVert_{L^2}^2 + \lVert (1 + y)^m \omega \rVert_{L^2}^4 \lVert (1 + y)^m \partial_{xx} u \rVert_{L^2}^2,
\end{align*}
where we have used Lemmas \ref{hardylemma} and \ref{vboundlemma} and Corollary \ref{vboundcorollary}, estimate \eqref{velocityLinftyestimate}, as well as the Ladyzhenskaya inequality \eqref{ladyzhenskayainequality}. \\
{\noindent \bf Weighted $L^2$-estimate for $\partial_y \omega$:} Taking the $y$-derivative of equation \eqref{vorticityequation} yields
\begin{equation*}
\partial_t \partial_y \omega + u \partial_x \partial_y \omega + v \partial_y^2 \omega + \omega \partial_x \omega - \partial_x u \partial_y \omega - \partial_x^2 \partial_y \omega = 0.
\end{equation*}
We take the action with $\chi_R (1 + y)^{2 m + 4} \partial_y \omega$, which gives
\begin{align*}
\frac{d}{d t} \lVert (1 + y)^{m+2} &\partial_y \omega \rVert_{L^2}^2 + 2 \mu \lVert (1 + y)^{m+2} \partial_{yx} \omega \rVert_{L^2}^2 \\
&= - 2 \int_\Omega (1 + y)^{2m + 4} \chi_R \partial_y \omega \big[ \omega \partial_x \omega - \partial_x u \partial_y \omega \bigg] dx dy \\
&- \int_\Omega (1 + y)^{2m + 4} \chi_R \big[ \partial_x (u (\partial_y \omega)^2) + \partial_y (v (\partial_y \omega)^2) \bigg] dx dy \eqqcolon I_1 + I_2 + I_3 + I_4.
\end{align*}
We treat these four terms in turn, after integrating by parts we have
\begin{align*}
I_1 &= (2m + 4) \int_\Omega (1 + y)^{2m + 3} \chi_R \omega^2 \partial_x \omega dx dy + \int_\Omega (1 + y)^{2m + 4} \chi_R \omega^2 \partial_{xy} \omega dx dy \\
&+ \int_\Omega (1 + y)^{2m + 4} \chi_R' \omega^2 \partial_x \omega dx dy \eqqcolon I_{1,1} + I_{1,2} + I_{1,3}.
\end{align*}
We notice that $I_{1,1} = I_{1,3} = 0$, by integrating with respect to $x$. In order to estimate the term $I_{1,2}$, we use the Ladyzhenskaya inequality to derive that (similarly to inequality \eqref{ladyzhenskayainequality})
\begin{equation*}
\lVert (1 + y)^{m/2 + 1} \omega \rVert_{L^4} \lesssim \lVert (1 + y)^{m + 1} \omega \rVert_{L^2}^2 + \lVert (1 + y)^{m + 1} \omega \rVert_{L^2} \lVert (1 + y)^{m + 1} \nabla \omega \rVert_{L^2}.
\end{equation*}
Then we have 
\begin{align*}
\lvert I_{1,2} \rvert &\lesssim \lVert (1 + y)^{m + 2} \partial_{xy} \omega \rVert_{L^2} \lVert (1 + y)^{m/2 + 1} \omega \rVert_{L^4}^2 \\
&\lesssim \lVert (1 + y)^{m + 2} \partial_{xy} \omega \rVert_{L^2} \big[\lVert (1 + y)^{m + 1} \omega \rVert_{L^2}^2 + \lVert (1 + y)^{m + 1} \omega \rVert_{L^2} \lVert (1 + y)^{m + 1} \nabla \omega \rVert_{L^2} \big].
\end{align*}
In order to treat the second term, we have
\begin{align*}
\lvert I_2 \rvert &= 4 \bigg\lvert \int_\Omega (1 + y)^{2m + 4} \chi_R \partial_{xy} \omega u \partial_y \omega dx dy \bigg\rvert \lesssim \lVert u \rVert_{L^\infty} \lVert (1 + y)^{m+2} \partial_y \omega \rVert_{L^2} \lVert (1 + y)^{m+2} \partial_{xy} \omega \rVert_{L^2}.
\end{align*}
For the third term, we have
\begin{align*}
I_3 = - \int_\Omega (1 + y)^{2m + 4} \chi_R \partial_x (u (\partial_y \omega)^2) dx dy = 0.
\end{align*}
Finally, for the fourth term we have
\begin{align*}
\lvert I_4 \rvert &\lesssim \bigg\lvert \int_\Omega (1 + y)^{2m + 3} \chi_R v (\partial_y \omega)^2 dx dy \bigg\rvert + \bigg\lvert \int_\Omega (1 + y)^{2m + 4} \chi_R' v (\partial_y \omega)^2 dx dy \bigg\rvert \\
&\lesssim \lVert v \rVert_{L^\infty} \lVert (1 + y)^{m+2} \partial_y \omega \rVert_{L^2}^2,
\end{align*}
where we used Lemma \ref{vboundlemma}.\\
{\noindent \bf Weighted $L^2$-estimate for $\partial_x \omega$:} Taking the inner product of equation \eqref{vorticityequation} with $(1 + y)^{2m + 2 } \partial_{xx} \omega$ then gives
\begin{align}
	\frac{d}{d t} \lVert (1 + y)^{m+1} &\partial_x \omega \rVert_{L^2}^2 + 2 \mu \lVert (1 + y)^{m+1} \partial_{xx} \omega \rVert_{L^2}^2 \nonumber \\
	&= - \int_{\Omega} (1 + y)^{2m+2} \partial_{xx} \omega \big[ u  \partial_x \omega + v \partial_y \omega \big] dx dy \nonumber \\
	&\lesssim \lVert (1 + y)^{m + 1} \partial_{xx} \omega \rVert_{L^2} \bigg[ \lVert u \rVert_{L^\infty} \lVert (1 + y)^{m+1} \partial_x \omega \rVert_{L^2} + \lVert v \rVert_{L^\infty} \lVert (1 + y)^{m+1} \partial_y \omega \rVert_{L^2} \bigg] \nonumber,
\end{align}
where we have used the previous estimates.
\end{proof}
\subsection{Proof of the higher order energy estimates}
\begin{proof}[Proof of Lemma \ref{higherorderestimatelemma}]
Now we will prove the higher order estimates by induction, by using Lemmas \ref{horizontaladvectionlemma} and \ref{verticaladvectionlemma}. We will proceed by induction (until we have reached the regularity exponent claimed in the theorem, which needs to be at least $4$). Suppose we have the following global estimate on the solution such that $u \in L^\infty ((0,T); H^{k,m} (\Omega))$ and $\partial_x u \in L^2 ((0,T); H^{k,m} (\Omega))$ for $k \geq 2$ and $m > 1$ uniformly on the time interval $[0, T^*)$ (as was shown in the case $k = 2$ in Lemma \ref{H2mestimatelemma}), we will now show that in fact $u \in L^\infty ((0,T); H^{k+1,m} (\Omega))$ and $\partial_x u \in L^2 ((0,T); H^{k+1,m} (\Omega))$ where the norms are bounded uniformly on the time interval $[0, T^*)$, provided that $u_0 \in H^{s,m} (\Omega)$. We assume that the solution $u$ already has this regularity on some time interval $[0,T^{**})$ (as was shown in Theorem \ref{localwellposednessresult}), in order to compute the global-in-time energy estimates. Here we prove that this regularity is propagated uniformly in time. 

Computing the $H^{k+1,m}$-estimate then leads to 
\begin{align*}
\frac{d}{d t} \lVert u \rVert_{H^{k+1,m}}^2 + \mu \lVert \partial_x u \rVert_{H^{k+1,m}}^2 &\lesssim \big(\lVert u \rVert_{H^{k,m}}^2 + \lVert \partial_x u \rVert_{H^{k,m}}^2 + \lVert u \rVert_{H^{2,m}}^4 + \lVert v \rVert_{L^\infty} + 1 \big) \lVert u \rVert_{H^{k+1,m}}^2
\end{align*} 
where we have used Lemmas \ref{horizontaladvectionlemma} and Lemma \ref{verticaladvectionlemma}. By the inductive assumption, as well as Lemma \ref{vboundlemma}, we know that $\big(\lVert u \rVert_{H^{k,m}}^2 + \lVert \partial_x u \rVert_{H^{k,m}}^2 + \lVert u \rVert_{H^{2,m}}^4 + \lVert v \rVert_{L^\infty} + 1 \big) \in L^1 (0,T)$. Therefore by Gronwall's inequality we know that $u \in L^\infty ((0,T); H^{k+1,m} (\Omega))$ and $\partial_x u \in L^2 ((0,T); H^{k+1,m} (\Omega))$, where the bound is uniform on $[0, T^*)$. \\
{\noindent \bf Weighted $L^2$-estimate for $\partial_y^s u$:} The only case that is left is the proof of the global weighted estimate for $\partial_y^s u$ (as we cannot apply Lemma \ref{verticaladvectionlemma}, which requires control of $\partial_y^{s+1} u$). We apply $s$ $y$-derivatives to equation \eqref{hydrostaticnavierstokes1}, and subsequently multiply with $\big[ \chi_R (1 + y)^{2m + 2s} \partial_y^s u^\lambda \big]^\lambda$ and integrating over $\Omega$ we get (where we have used the even/odd-extension for $u$ and $v$ in order to mollify the solution near the boundary)
\begin{align*}
\frac{1}{2} \frac{d}{d t} &\lVert \chi_R^{1/2} (1 + y)^{m+s} \partial_y^s u^\lambda \rVert_{L^2}^2 + \mu \lVert \chi_R^{1/2} (1 + y)^{m+s} \partial_y^s \partial_x u^\lambda \rVert_{L^2}^2\\
&+ \int_\Omega \chi_R (1 + y)^{2m + 2s} \partial_y^s (u \partial_x u)^\lambda \partial_y^s u^\lambda dx dy \\
&+ \int_\Omega \chi_R (1 + y)^{2m + 2s} \partial_y^s (v \partial_y u)^\lambda \partial_y^s u^\lambda dx dy = 0.
\end{align*}
In the vertical advection term we first study the highest order term, which is given by
\begin{equation*}
\int_\Omega \chi_R (1 + y)^{2m + 2s} (v \partial_y^{s+1} u)^\lambda \partial_y^s u^\lambda dx dy.
\end{equation*}
Adding and subtracting the term $\int_\Omega \chi_R (1 + y)^{2m + 2s} v \partial_y^{s+1} u^\lambda \partial_y^s u^\lambda dx$, leads to the study of the following commutator
\begin{align*}
&\int_\Omega \chi_R (1 + y)^{2m + 2s} \big[ (v \partial_y^{s+1} u)^\lambda - v \partial_y^{s+1} u^\lambda \big] \partial_y^s u^\lambda dx dy \\
&= \int_\Omega \chi_R (1 + y)^{2m + 2s} \big[\partial_y (v \partial_y^s u)^\lambda - v \partial_y^{s+1} u^\lambda \big] \partial_y^s u^\lambda dx dy \\
&+ \int_\Omega \chi_R (1 + y)^{2m + 2s} (\partial_x u \partial_y^s u)^\lambda \partial_y^s u^\lambda dx dy \\
&= \int_\Omega \chi_R (1 + y)^{2m + 2s} \int_{\mathbb{R}^2} \bigg[ \partial_{z_2} \phi_\lambda (z) \big[ v (x - z) \partial_y^s u (x - z) - v (x) \partial_y^s u(x - z) \big] \bigg] dz \partial_y^s u^\lambda dx dy \\
&+ \int_\Omega \chi_R (1 + y)^{2m + 2s} (\partial_x u \partial_y^s u)^\lambda \partial_y^s u^\lambda dx dy.
\end{align*}
We can rewrite the integral inside the commutator term as follows
\begin{align*}
&\int_{\mathbb{R}^2} \bigg[ \partial_{z_2} \phi_\lambda (z) \big[ v (x - z) - v (x) \big] \partial_y^s u(x - z) \bigg] dz \\
&= \int_{\mathbb{R}^2} \bigg[ \partial_{z_2} \phi_\lambda (z) \big[ v (x - z) - v (x) \big] \big(\partial_y^s u(x - z) - \partial_y^s u(x) \big) \bigg] dz - (\partial_x u)^\lambda \partial^s_y u.
\end{align*}
The integral term can then be estimated as follows
\begin{align*}
&\bigg\lVert \int_{\mathbb{R}^2} \bigg[ \partial_{z_2} \phi_\lambda (z) \big[ v (x - z) - v (x) \big] \big(\partial_y^s u(x - z) - \partial_y^s u(x) \big) \bigg] dz \bigg\rVert_{L^2} \\
&\lesssim \lVert \nabla v \rVert_{L^\infty} \int_{\mathbb{R}^2} \lvert \partial_{z_2} \phi_\lambda \rvert \lvert z \rvert \lVert \partial_y^s u(x - z) - \partial_y^s u(x) \rVert_{L^2} dz \\
&\lesssim \lVert \nabla v \rVert_{L^\infty} \int_{\mathbb{R}^2} \lvert \partial_{z_2} \phi \rvert \lvert z \rvert \lVert \partial_y^s u(x - \lambda z) - \partial_y^s u(x) \rVert_{L^2} dz \xrightarrow[]{\lambda \rightarrow 0} 0.
\end{align*}
Next we compute the correction term $\int_\Omega \chi_R (1 + y)^{2m + 2s} v \partial_y^{s+1} u^\lambda \partial_y^s u^\lambda dx$ (which we had added and subtracted to obtain a commutator, which we have estimated above), we have
\begin{align*}
&\int_\Omega \chi_R (1 + y)^{2m + 2s} v \partial_y^{s+1} u^\lambda \partial_y^s u^\lambda dx dy = - (m + s)\int_\Omega \chi_R (1 + y)^{2m + 2s - 1} v (\partial_y^s u^\lambda)^2 dx dy \\
&+ \int_\Omega \chi_R (1 + y)^{2m + 2s} \partial_x u (\partial_y^s u^\lambda)^2 dx dy - \int_\Omega \chi_R' (1 + y)^{2m + 2s} v (\partial_y^s u^\lambda)^2 dx dy.
\end{align*}
Collecting all these terms, we obtain the following energy estimate
\begin{align*}
0 &= \frac{1}{2} \frac{d}{d t} \lVert \chi_R^{1/2} (1 + y)^{m+s} \partial_y^s u^\lambda \rVert_{L^2}^2 + \mu \lVert \chi_R^{1/2} (1 + y)^{m+s} \partial_y^s \partial_x u^\lambda \rVert_{L^2}^2\\
&+ \int_\Omega \chi_R (1 + y)^{2m + 2s} \partial_y^s (u \partial_x u)^\lambda \partial_y^s u^\lambda dx dy + \sum_{k=1}^s {s \choose k} \int_\Omega \chi_R (1 + y)^{2m + 2s} (\partial_y^k v \partial_y^{s + 1 - k} u)^\lambda \partial_y^s u^\lambda dx dy \\
&+ \int_\Omega \chi_R (1 + y)^{2m + 2s} \big[ (\partial_x u \partial_y^s u)^\lambda - (\partial_x u)^\lambda \partial_y^s u \big] \partial_y^s u^\lambda dx dy - (m + s)\int_\Omega \chi_R (1 + y)^{2m + 2s - 1} v (\partial_y^s u^\lambda)^2 dx dy \\
&+ \int_\Omega \chi_R (1 + y)^{2m + 2s} \partial_x u (\partial_y^s u^\lambda)^2 dx dy - \int_\Omega \chi_R' (1 + y)^{2m + 2s} v (\partial_y^s u^\lambda)^2 dx dy \\
&+ \int_\Omega \chi_R (1 + y)^{2m + 2s} \int_{\mathbb{R}^2} \bigg[ \partial_{z_2} \phi \bigg[ \frac{v (x - \lambda z) - v (x)}{\lambda} \bigg] \big(\partial_y^s u(x - \lambda z) - \partial_y^s u(x) \big) \bigg] dz \partial_y^s u^\lambda dx dy.
\end{align*}
Sending $\lambda \rightarrow 0$ in this estimate gives us that
\begin{align*}
0 &= \frac{1}{2} \frac{d}{d t} \lVert \chi_R^{1/2} (1 + y)^{m+s} \partial_y^s u \rVert_{L^2}^2 + \mu \lVert \chi_R^{1/2} (1 + y)^{m+s} \partial_y^s \partial_x u \rVert_{L^2}^2\\
&+ \int_\Omega \chi_R (1 + y)^{2m + 2s} \partial_y^s (u \partial_x u) \partial_y^s u dx dy + \sum_{k=1}^s {s \choose k} \int_\Omega \chi_R (1 + y)^{2m + 2s} \partial_y^k v \partial_y^{s + 1 - k} u \partial_y^s u dx dy \\
&- (m + s)\int_\Omega \chi_R (1 + y)^{2m + 2s - 1} v (\partial_y^s u)^2 dx dy + \int_\Omega \chi_R (1 + y)^{2m + 2s} \partial_x u (\partial_y^s u)^2 dx dy \\
&- \int_\Omega \chi_R' (1 + y)^{2m + 2s} v (\partial_y^s u)^2 dx dy \\
&\eqqcolon \frac{1}{2} \frac{d}{d t} \lVert \chi_R^{1/2} (1 + y)^{m+s} \partial_y^s u \rVert_{L^2}^2 + \mu \lVert \chi_R^{1/2} (1 + y)^{m+s} \partial_y^s \partial_x u \rVert_{L^2}^2 + J_1 + J_2 + J_3 + J_4 + J_5.
\end{align*}
We have by Lemma \ref{horizontaladvectionlemma} that
\begin{align*}
\lvert J_1 \rvert &\lesssim \lVert u \rVert_{H^{s-1,m}}^2 \lVert u \rVert_{H^{s,m}}^2 + \frac{\mu}{4} \lVert (1 + y)^{m+s} \partial_y^s \partial_x u \rVert_{L^2}^2.
\end{align*}
By Lemma \ref{verticaladvectionlemma} we have
\begin{align*}
\lvert J_2 \rvert &\lesssim (\lVert u \rVert_{H^{s-1,m}}^2 + \lVert \partial_x u \rVert_{H^{s-1,m}}^2 + \lVert u \rVert_{H^{2,m}}^4 + 1) \lVert u \rVert_{H^{s,m}}^2 + \frac{\mu}{4} \lVert \partial_x u \rVert_{H^{s+1,m}}^2.
\end{align*}
We then estimate the remaining terms as follows
\begin{align*}
\lvert J_3 \rvert &\lesssim \lVert v \rVert_{L^\infty} \lVert u \rVert_{H^{s,m}}^2, \\
\lvert J_4 \rvert &\lesssim \lVert \partial_x u \rVert_{L^\infty} \lVert u \rVert_{H^{s,m}}^2, \\
\lvert J_5 \rvert &\lesssim \int_\Omega \lvert \chi_R' (1 + y)^{2m + 2s} v (\partial_y^s u)^2 \rvert dx \xrightarrow[]{R \rightarrow \infty} 0,
\end{align*}
where we have used that $(1 + y)^{2m + 2s} v (\partial_y^s u)^2 \in L^1 (\Omega)$ because $u \in H^{s,m} (\Omega)$ and $v \in L^\infty (\Omega)$ (due to Lemma \ref{vboundlemma}). Collecting the estimates for $J_1, \ldots, J_5$ and sending $R \rightarrow \infty$ then gives
\begin{align*}
\frac{1}{2} &\frac{d}{d t} \lVert (1 + y)^{m+s} \partial_y^s u \rVert_{L^2}^2 + \mu \lVert (1 + y)^{m+s} \partial_y^s \partial_x u \rVert_{L^2}^2 \lesssim (\lVert u \rVert_{H^{s-1,m}}^2 + \lVert \partial_x u \rVert_{H^{s-1,m}}^2 + \lVert u \rVert_{H^{2,m}}^4 + 1) \lVert u \rVert_{H^{s,m}}^2.
\end{align*}
Combining this bound with the estimate for $\partial_x \partial^\alpha u$ with $\lvert \alpha \rvert = s - 1$ (which follows in a similar manner as the lower order energy estimates from before) gives us that
\begin{align*}
\frac{d}{d t} \lVert u \rVert_{H^{s,m}}^2 + \mu \lVert \partial_x u \rVert_{H^{s,m}}^2 &\lesssim \big(\lVert u \rVert_{H^{s-1,m}}^2 + \lVert \partial_x u \rVert_{H^{s-1,m}}^2 + \lVert u \rVert_{H^{2,m}}^4 + 1 \big) \lVert u \rVert_{H^{s,m}}^2.
\end{align*} 
This completes the proof of the highest order energy estimate, which completes the induction argument that the regularity $u \in L^\infty ((0,T); H^{s,m} (\Omega))$ and $\partial_x u \in L^2 ((0,T); H^{s,m} (\Omega))$ is preserved globally in time. 
\end{proof}

\section{The proof of anomalous dissipation} \label{proofmainresultsection}

First, we recall the proof of the following elementary trace lemma.
\begin{lemma} \label{tracelemma}
Let $f \in H^1 (\Omega)$ such that $\lim_{y \rightarrow \infty} f(x,y) = 0$, then it holds that
\begin{equation}
\int_{\mathbb{T}^2} \lvert f(x,0) \rvert^2 dx \leq \int_\Omega \lvert f \rvert^2 dx + \int_\Omega \lvert \partial_y f \rvert^2 dx.
\end{equation}
\end{lemma}
\begin{proof}
Let us assume that $f \in C^\infty (\Omega)$ for the moment. Then by the fundamental theorem of calculus it holds that
\begin{equation}
\lvert f(x,0) \rvert^2 = -\int_0^\infty \partial_y (f(x,y))^2 dy
\end{equation}
Then integrating with respect to $x$ over $\mathbb{T}$ gives
\begin{equation*}
\int_{\mathbb{T}^2} \lvert f(x,0) \rvert^2 dx = - 2 \int_\Omega f \partial_y f dx.
\end{equation*}
Then by applying Young's inequality we find that
\begin{equation*}
\int_{\mathbb{T}^2} \lvert f(x,0) \rvert^2 dx \leq \int_\Omega \lvert f \rvert^2 dx + \int_\Omega \lvert \partial_y f \rvert^2 dx.
\end{equation*}
The general case for $f \in H^1 (\Omega)$ follows by means of a density argument.
\end{proof}
We also need to recall the following classical result on the 1D Burgers equation, see for instance \cite[p. 5]{biryuk2001}, \cite[Lemma 5.6]{boritchev2014} and \cite[p. 390]{eyink2015}.
\begin{theorem} \label{burgersanomalousdissipation}
Let $w_\mu : \mathbb{T} \times [0,T] \rightarrow \mathbb{R}$ be the unique (global) strong solution of the 1D viscous Burgers equation
\begin{equation}
\partial_t w_\mu + w_\mu \partial w_\mu - \mu \partial_{xx} w_\mu = 0, \quad w_\mu \lvert_{t = 0} = w_0.
\end{equation}
Then if $w_0$ is not constant and mean-free (as a function on $\mathbb{T}$), i.e. $w_0' (x) \neq 0$ for some $x \in \mathbb{T}$, then the sequence of solutions $\{w_\mu \}_{\mu > 0}$ exhibits anomalous dissipation as $\mu \rightarrow 0$. In other words, there exists a finite $T > 0$ for which we have
\begin{equation}
\liminf_{\mu \rightarrow 0} \mu \int_0^T \int_{\mathbb{T}} \lvert \partial_x w_\mu \rvert^2 dx dt > 0. 
\end{equation}
\end{theorem}
Now we can provide the proof of the main result of this paper, namely Theorem \ref{mainresult}.
\begin{proof}[Proof of Theorem \ref{mainresult}]
By Theorem \ref{globalwellposednessresult} we know that for any $\mu > 0$ the hydrostatic Navier-Stokes equations \eqref{hydrostaticnavierstokes1}-\eqref{hydrostaticnavierstokes2} possess a global-in-time strong solution $u_\mu$ such that $u \in L^\infty ((0,T); \break H^{s,m} (\Omega))$ and $\partial_x u \in L^2 ((0,T); H^{s,m} (\Omega))$ for some fixed $s \geq 4$ and $m > 1$. One can check that $\partial_{xx} u \in L^2 ((0,T); H^{s-1,m} (\Omega))$ and $u \partial_x u \in L^2 ((0,T); H^{s-1,m} (\Omega))$ (using the fact that $H^{s-1,m} (\Omega)$ is an algebra). It follows that $v \in L^2 ((0,T); H^{s,m-1} (\Omega))$ due to Lemma \ref{hardylemma}, then by using the algebra property of $H^{s-1, m-1} (\Omega)$ we infer that $v \partial_y u \in L^2 ((0,T); H^{s-1,m-1} (\Omega))$. Therefore we conclude $\partial_t u \in L^2 ((0,T); H^{s-1,m-1} (\Omega))$. We find that $u \in C([0,T]; H^{s-1,m-1} (\Omega))$ and also that $u \in C([0,T]; H^{s-\epsilon} (\Omega))$ for any $\epsilon > 0$ by an interpolation argument. Then by using the Sobolev embedding theorem, we infer that $u, \nabla u, \Delta u \in C^0 (\Omega \times [0,T])$. Then it follows that $v \in C^0 (\Omega \times [0,T])$ and from equation \eqref{hydrostaticnavierstokes1} we conclude that $\partial_t u \in C^0 (\Omega \times [0,T])$.

By restricting equation \eqref{hydrostaticnavierstokes1} to the line $y = 0$ (as $\partial_t u$, $- \mu \partial_{xx} u$ and $u \partial_x u$ are all continuous functions) and using boundary condition \eqref{boundarycondition} we deduce that $w_\mu \coloneqq u_\mu \lvert_{y = 0}$ satisfies the following equation
\begin{equation}
\partial_t w_\mu + w_\mu \partial_x w_\mu - \mu \partial_{xx} w_\mu = 0.
\end{equation}
By Theorem \ref{burgersanomalousdissipation} we know that
\begin{equation} \label{anomalousdissipationburgersproof}
\liminf_{\mu \rightarrow 0} \mu \int_0^T \int_{\mathbb{T}} \lvert \partial_x w_\mu \rvert^2 dx dt > 0. 
\end{equation}
By Lemma \ref{tracelemma}, we have
\begin{equation}
\mu \int_0^T \int_{\mathbb{T}} \lvert \partial_x w_\mu \rvert^2 dx dt \leq \mu \int_0^T \int_\Omega \lvert \partial_x u_\mu \rvert^2 dx dt + \mu \int_0^T \int_\Omega \lvert \partial_x \omega_\mu \rvert^2 dx dt.
\end{equation}
Then by equation \eqref{anomalousdissipationburgersproof} it follows that we either have
\begin{equation*}
\limsup_{\mu \rightarrow 0} \mu \int_0^T \int_\Omega \lvert \partial_x u_\mu \rvert^2 dx dt > 0,
\end{equation*}
or we have
\begin{equation*}
\limsup_{\mu \rightarrow 0} \mu \int_0^T \int_\Omega \lvert \partial_x \omega_\mu \rvert^2 dx dt > 0,
\end{equation*}
which concludes the proof. Therefore, either anomalous dissipation of energy or enstrophy occurs. 
\end{proof}
\section{The case of nontrivial pressure} \label{pressuresection}
Now we make some remarks on the more general case, i.e. when $U$ is not constant and $P \neq 0$. It means that the trace on the boundary of the solution $u$ of the hydrostatic Navier-Stokes equations \eqref{hydrostaticnavierstokes1}-\eqref{hydrostaticnavierstokes2} satisfies the following equation 
\begin{equation} \label{generaltraceequation}
\partial_t w_\mu + w_\mu \partial_x w_\mu - \mu \partial_{xx} w_\mu + \partial_x P = 0,
\end{equation}
where we recall that $w_\mu = u_\mu \lvert_{y = 0}$. We notice that equation \eqref{generaltraceequation} can be viewed as a Burgers equation with forcing. In this section, we prove blow-up for the forced Burgers equations (as we recall that $\partial_x P$ is a given function) using a new proof (which we have not been able to locate in the literature, but it is related to the results in \cite{larios2016}).
\begin{theorem} \label{burgerstheorem}
Let $w : \mathbb{T} \times [0,T] \rightarrow \mathbb{R}$ be a solution of the forced inviscid Burgers equation
\begin{equation}
\partial_t w + w \partial_x w = f,
\end{equation}
where $f : \mathbb{T} \rightarrow \mathbb{R}$ is a given smooth forcing. Moreover, assume that $w \lvert_{t = 0} \; = w_0$, where $w_0 \in C^\infty (\mathbb{T})$. We impose the following relation between the forcing and initial data
\begin{equation}
\frac{1}{2} \lVert (\partial_x w_0)^- \rVert_{L^2}^2  > \lVert \partial_x f \rVert_{L^2},
\end{equation}
where $g^- \coloneqq - \frac{1}{2} (g - \lvert g \rvert)$ denotes the negative part of a function $g$. Then there exists a time $T$ such that
\begin{equation}
\lim_{t \rightarrow T} \lVert (\partial_x w)^- (\cdot, t) \rVert_{L^2} \rightarrow \infty.
\end{equation}
\end{theorem}
\begin{proof}
Taking the $x$-derivative of the Burgers equation gives
\begin{equation}
\partial_t \partial_x w + w \partial_{xx} w + (\partial_x w)^2 = \partial_x f.
\end{equation}
Formally, we want to take the $L^2$-action with $(\partial_x w)^{-}$. To derive this energy estimate rigorously, we first introduce the following quantity (for a given $\epsilon > 0$)
\begin{equation}
a_\epsilon (x,t) \coloneqq \sqrt{\lvert \partial_x w (x,t) \rvert^2 + \epsilon^2}.
\end{equation}
We compute that
\begin{align*}
\partial_t a_\epsilon &= \frac{\partial_x w}{a_\epsilon} \partial_{xt} w = \frac{\partial_x w}{a_\epsilon} \big[ - w \partial_{xx} w - (\partial_x w)^2 + \partial_x f \big] \\
&= - w \partial_x a_\epsilon - (\partial_x w) a_\epsilon + \epsilon^2 \frac{\partial_x w}{a_\epsilon} + \partial_x f \frac{\partial_x w}{a_\epsilon}.
\end{align*}
We will approximate the negative part of $\partial_x w$ (with the negative sign included) with $\frac{1}{2} (\partial_x w - a_\epsilon)$, we can write the following equation for the latter quantity
\begin{align*}
\frac{1}{2} &\partial_t (\partial_x w - a_\epsilon) + \frac{1}{2} w \partial_x (\partial_x w - a_\epsilon) + \frac{1}{2} \partial_x w (\partial_x w - a_\epsilon) + \frac{\epsilon^2}{2} \frac{\partial_x w}{a_\epsilon} = \frac{\partial_x f}{2} \bigg( 1 -  \frac{\partial_x w}{a_\epsilon} \bigg).
\end{align*}
Taking the $L^2$-inner product with $\frac{1}{2} (\partial_x w - a_\epsilon)$ gives us that
\begin{align*}
&\frac{1}{8} \frac{d}{d t} \lVert \partial_x w - a_\epsilon \rVert_{L^2}^2 = \int_{\mathbb{T}} \frac{\partial_x f}{4} \bigg( 1 -  \frac{\partial_x w}{a_\epsilon} \bigg) (\partial_x w - a_\epsilon) dx - \int_{\mathbb{T}} \frac{\epsilon^2}{2} \frac{\partial_x w}{a_\epsilon} (\partial_x w - a_\epsilon) dx \\
&- \frac{1}{8} \int_{\mathbb{T}} w \partial_x \big[ (\partial_x w - a_\epsilon)^2 \big] dx - \frac{1}{4} \int_{\mathbb{T}} \partial_x w (\partial_x w - a_\epsilon)^2 dx \\
&= \int_{\mathbb{T}} \frac{\partial_x f}{4} \bigg( 1 -  \frac{\partial_x w}{a_\epsilon} \bigg) (\partial_x w - a_\epsilon) dx - \int_{\mathbb{T}} \frac{\epsilon^2}{2} \frac{\partial_x w}{a_\epsilon} (\partial_x w - a_\epsilon) dx - \frac{1}{8} \int_{\mathbb{T}} \partial_x w (\partial_x w - a_\epsilon)^2 dx.
\end{align*}
Sending $\epsilon \rightarrow 0$, and denoting the negative part of $\partial_x w$ (i.e. without the sign) by $(\partial_x w)^-$, gives us that
\begin{align*}
\frac{1}{2} \frac{d}{d t} \lVert (\partial_x w)^- \rVert_{L^2}^2 &
= - \frac{1}{2} \int_{\mathbb{T}} \partial_x w ((\partial_x w)^-)^2 dx - \int_{\mathbb{T}} \partial_x f (\partial_x w)^- dx \\
&= \frac{1}{2} \int_{\mathbb{T}} ((\partial_x w)^-)^3 dx - \int_{\mathbb{T}} \partial_x f (\partial_x w)^- dx \\
&\geq \frac{1}{2} \lVert (\partial_x w)^- \rVert_{L^2}^3 - \lVert (\partial_x w)^- \rVert_{L^2} \lVert \partial_x f \rVert_{L^2}.
\end{align*}
where we have used Hölder's inequality $\lVert (\partial_x w)^- \rVert_{L^3} \geq \lVert (\partial_x w)^- \rVert_{L^2}$ (and also $(\partial_x w)^- \geq 0$) and the fact that $\mathbb{T}$ has unit length.
Now by an ODE argument (as we have obtained a Riccati inequality), one can see that if
\begin{equation*}
\frac{1}{2} \lVert (\partial_x w_0)^- \rVert_{L^2}^2 - \lVert \partial_x f \rVert_{L^2} > 0,
\end{equation*}
then the norm $\lVert (\partial_x w)^- \rVert_{L^2}$ blows up in finite time. 
\end{proof}

In order to extend Theorem \ref{mainresult} to the case $\partial_x P \neq 0$, one needs to construct a BV entropy solution for the forced Burgers equation and prove anomalous dissipation on the boundary by using the blow-up result given above. The rest of the proof will then proceed in a similar manner (by extending Theorem \ref{globalwellposednessresult} to the case of general pressure).

\section{Remarks on the formulation of the (infinite-time) dissipation anomaly in terms of the velocity fluctuations} \label{infinitetimesection}
In this section, we will make some remarks on the definition of anomalous dissipation in the presence of forcing. As for instance noted in \cite{constantin2014} (which proved the absence of anomalous dissipation for the forced critial viscous SQG equations), one can define the dissipation anomaly both in the finite-time and infinite-time average setting. In the infinite-time average setting, the presence of a forcing is required, as otherwise the time-averaged energy dissipation goes to zero as the time interval goes to infinity. For the infinite-time average to be nontrivial in the case of zero forcing one would need to take a distinguished limit of zero viscosity and infinite time. 

In the previous part of this paper, we have considered anomalous dissipation in the finite-time average setting. Now we consider the presence and role of forcing. As (fully-developed) turbulence is about the long-time behaviour of the fluid motion, it is therefore natural to study the viscous energy dissipation (and by extension the dissipation anomaly) by means of infinite-time averages. However, for general bounded functions (of time), the infinite-time average need not to be well-defined. Therefore in what follows we will define the infinite-time average using the concept of a Banach limit. Such limits are defined first on a subset of the bounded functions, namely the functions where the infinite-time average using the standard limit exists, and then extended to all bounded functions by means of the Hahn-Banach theorem. We will denote the Banach limit by means of $\Lim$, further details can be found in \cite[Chapter IV, Section 1.3 and Appendix A.2]{foiasbook}. Therefore, we define the following infinite-time average (as our interpretation of an ensemble average)
\begin{equation}
\langle f \rangle \coloneqq \Lim_{T \rightarrow \infty} \frac{1}{T} \int_0^T f dt,
\end{equation}
where $f : [0, \infty) \rightarrow \mathbb{R}_+$ is an $L^\infty ([0, \infty))$-function. Using the Banach limit, one can define the infinite-time average of the viscous energy dissipation, and one can study the behaviour of the viscous dissipation in the vanishing viscosity limit. However, in this section we will construct two elementary examples for which it holds that
\begin{equation} \label{totaldissipation}
\liminf_{\nu \rightarrow 0} \nu \big\langle \lVert \nabla u_\nu \rVert_{L^2}^2 \big\rangle > 0.
\end{equation}
These two examples however do not exhibit any properties that one expects from the theory of turbulence. This therefore suggests that \eqref{totaldissipation} is not a suitable definition of anomalous dissipation in the forced and infinite-time average setting.

The main point that we make in this section, is that if one wishes to define anomalous dissipation in the forced and infinite-time average setting, one should define the dissipation anomaly in terms of the fluctuation of the solution around the mean flow rather than the entire solution. This point of view (in the case of experimental studies of the dissipation anomaly) is mentioned for instance in \cite{vassilicos}. To be more precise, consider the case where the viscous equation (which will be either the Navier-Stokes or heat equation in our case) possesses an invariant measure $\mu$ on the phase space $H$ of the equations. Then we can define the mean flow in the following way
\begin{equation*}
\overline{V} \coloneqq \int_H V' d \mu (V').
\end{equation*}
For a solution $V$, we can define its fluctuation $\widetilde{V}$ in the following way
\begin{equation*}
\widetilde{V} \coloneqq V - \overline{V}.
\end{equation*}
Now we proceed to give the following definition of anomalous dissipation, for a general PDE with a viscous term.
\begin{definition}
We say that a sequence of solutions $\{ V_\nu \}$ to a viscous PDE exhibits anomalous dissipation as $\nu \rightarrow 0$ in the infinite-time average setting if
\begin{equation}
\liminf_{\nu \rightarrow 0} \nu \big\langle \lVert \nabla \widetilde{V}_\nu \rVert_{L^2}^2 \big\rangle > 0.
\end{equation}
\end{definition}
In this paper, we will illustrate the role of the fluctuations in the simplest possible case, namely where the attractor of the viscous equation consists of a single steady state $u^*$. Therefore the invariant measure $\mu$ is just a Dirac measure on the steady state $u^*$. The two examples that we will treat here concern the forced heat equation and the two-dimensional Navier-Stokes equations with Kolmogorov forcing, which both have a unique steady state. As a result, in both these cases, the fluctuation of the velocity field is therefore given by the difference between the velocity field and the steady state.
\subsection{The heat equation}
Consider the heat equation on the domain $\mathbb{T}^d$ 
\begin{equation}
\partial_t \theta - \nu \Delta \theta = f, \quad \theta \lvert_{t = 0} = \theta_0.
\end{equation}
where $\theta : \mathbb{T}^d \times [0,T] \rightarrow \mathbb{R}$ and $f : \mathbb{T}^d \rightarrow \mathbb{R}$, where $f \neq 0$. We assume that $\int_{\mathbb{T}^d} f dx = \int_{\mathbb{T}^d} \theta_0 = 0$, and hence the solution $\theta$ remains mean-free. For simplicity, we take $\theta_0, f \in C^\infty (\mathbb{T}^d)$. We decompose the solution $\theta$ into the fluctuation $\theta_f$ and the steady state $\theta_s$
\begin{equation}
\theta \coloneqq \theta_s + \theta_f,
\end{equation}
where the stationary part satisfies
\begin{equation}
-\nu \Delta \theta_s = f,
\end{equation}
and the fluctuating part obeys the following equation
\begin{equation} \label{fluctuatingheatequation}
\partial_t \theta_f - \nu \Delta \theta_f = 0, \quad \theta_f \lvert_{t = 0} = \theta_0 - \theta_s.
\end{equation}
The stationary part can be solved as follows
\begin{equation} \label{stationarypartheatequation}
\theta_s = \nu^{-1} (-\Delta)^{-1} f.
\end{equation}
One can then compute that
\begin{equation}
\nu \int_{\mathbb{T}^d} \lvert \nabla \theta_s \rvert^2 dx = -\nu \int_{\mathbb{T}^d} \theta_s \Delta \theta_s dx = \int_{\mathbb{T}^d} \theta_s f dx = \nu^{-1} \int_{\mathbb{T}^d} \lvert (-\Delta)^{1/2} f \rvert^2 dx,
\end{equation}
where we have used identity \eqref{stationarypartheatequation}. By the smoothness of the components $\theta_s$ and $\theta_f$ of the solution, and the previous expression we deduce that
\begin{equation}
\lim_{\nu \rightarrow 0} \nu \bigg\langle \int_{\mathbb{T}^d} \lvert \nabla \theta_s \rvert^2 dx \bigg\rangle = \infty, \quad \lim_{\nu \rightarrow 0} \nu \bigg\langle \int_{\mathbb{T}^d} \lvert \nabla \theta_f \rvert^2 dx \bigg\rangle = 0.
\end{equation}
The second limit follows from computing the $L^2$-energy estimate for equation \eqref{fluctuatingheatequation}.
This result on the infinite-time dissipation anomaly provides an illustration of the fact that in the infinite-time regime anomalous dissipation should be defined in terms of the fluctuation around the (statistical) steady state, which is $\theta_s$ in this case, instead of in terms of the full solution.
\subsection{The two-dimensional Navier-Stokes equations}
We also illustrate this point of the view in the case of the two-dimensional Navier-Stokes equations, which are given by
\begin{equation}
\partial_t \mathbf{u} + (\mathbf{u} \cdot \nabla) \mathbf{u} - \nu \Delta \mathbf{u} + \nabla p = f, \quad \nabla \cdot \mathbf{u} = 0,
\end{equation}
where $\mathbf{u} : \mathbb{T}^2 \times [0,T] \rightarrow \mathbb{R}^2$ is the velocity field, $p : \mathbb{T}^2 \times [0,T] \rightarrow \mathbb{R}$ is the pressure and $f : \mathbb{T}^2 \times [0,T] \rightarrow \mathbb{R}^2$ is the (external) body forcing. We consider the case of Kolmogorov forcing
\begin{equation} \label{kolmogorovforcing}
f (\mathbf{x}) = \begin{pmatrix}
0 \\
\sin (2 \pi x_1)
\end{pmatrix},
\end{equation}
where we have written $\mathbf{x} = (x_1, x_2)$. 
For this choice of forcing the two-dimensional Navier-Stokes equations have the following steady state
\begin{equation} \label{kolmogorovsteadystate}
\overline{\mathbf{u}} = \frac{1}{4 \pi^2 \nu} \begin{pmatrix}
0 \\
\sin (2 \pi x_1)
\end{pmatrix}.
\end{equation}
It was shown in \cite{marchioro1986,marchioro1987} that the global attractor of the two-dimensional Navier-Stokes equations for the Kolmogorov forcing consists solely  of the steady state $\mathbf{u}$ given in equation \eqref{kolmogorovsteadystate}. A different proof of this result was given in \cite{constantin1988}, see also \cite[Appendix A.4, Chapter III]{foiasbook}. In particular, for all initial data $\bf{u}_0$ it holds that the associated (unique) solution $\mathbf{u}$ satisfies the following property
\begin{equation*}
\lim_{t \rightarrow \infty} \lVert \mathbf{u} (\cdot, t) - \overline{\mathbf{u}} \rVert_{L^2} = 0. 
\end{equation*}
If we define
\begin{equation}
\mathbf{u}_f \coloneqq \mathbf{u} - \overline{\mathbf{u}},
\end{equation}
it is a consequence of the estimates in \cite[Appendix A.4, Chapter III]{foiasbook} that
\begin{equation}
\lim_{\nu \rightarrow 0} \nu \bigg\langle \int_{\mathbb{T}^d} \lvert \nabla \mathbf{u}_f \rvert^2 d\mathbf{x} \bigg\rangle = 0.
\end{equation}
On the other hand, by a direct computation it is clear that
\begin{equation}
\lim_{\nu \rightarrow 0} \nu \bigg\langle \int_{\mathbb{T}^d} \lvert \nabla \overline{\mathbf{u}} \rvert^2 d\mathbf{x} \bigg\rangle = \lim_{\nu \rightarrow 0} \frac{1}{4 \pi^2 \nu} \bigg\langle \int_{\mathbb{T}^d} \lvert \cos (2 \pi x_1) \rvert^2 d\mathbf{x} \bigg\rangle = \infty.
\end{equation}
This again illustrates that the infinite-time dissipation anomaly should be defined in terms of the fluctuation around the (statistical) mean flow. 
\section{Conclusion} \label{conclusion}
In this paper, we have studied the hydrostatic Navier-Stokes equations \eqref{hydrostaticnavierstokes1}-\eqref{hydrostaticnavierstokes2}, which are also known as the primitive equations of oceanic dynamics with horizontal viscosity. In Theorem \ref{mainresult} we have shown that for a large class of initial data, either anomalous dissipation of energy or enstrophy occurs (or both). A key mechanism was the formation of a singularity at the boundary. This provides an illustration, as is commonly stated in the literature (see for instance \cite{eyink2024}), that anomalous dissipation is often driven by boundary effects. To the knowledge of the authors, Theorem \ref{mainresult} is the first rigorous example of anomalous dissipation in a nonlinear PDE describing an incompressible fluid in the absence of forcing. 
\section*{Acknowledgements}
D.W.B. would like to thank Lucas Huysmans and Simon Markfelder for useful discussions on the topic of this paper. D.W.B. acknowledges support from Institute for Advanced Study and the Simons Foundation through the Simons Initiative on the Geometry of Flows (Grant Award ID BD-Targeted-00017375, CDeL). D.W.B and E.S.T. were also supported in part by the DFG Research Unit FOR 5528 on Geophysical Flows.

\subsection*{AI declaration}
All the main ideas of this paper were developed by the authors, without assistance from AI. In the case of a few technical lemmas, several suggestions by ChatGPT Astra were helpful to the authors for developing the proofs of these lemmas. The authors wrote and edited this paper without any AI assistance. The authors take full responsibility for the scientific contents of this paper.

\footnotesize
\bibliographystyle{acm}
\bibliography{main}

\end{document}